\documentclass[11pt,a4paper]{article}
\usepackage[T1]{fontenc}
\usepackage[utf8]{inputenc}
\usepackage{lmodern}
\usepackage{amsmath,amssymb,amsthm}
\usepackage[margin=27mm]{geometry}
\usepackage{enumitem}
\usepackage{needspace}
\usepackage{tikz}
\usetikzlibrary{arrows.meta}
\usepackage{microtype}
\usepackage{cite}
\usepackage[hidelinks]{hyperref}
\hypersetup{pdftitle={},pdfauthor={}}
\newtheorem{theorem}{Theorem}[section]
\newtheorem{lemma}[theorem]{Lemma}
\newtheorem{corollary}[theorem]{Corollary}
\newtheorem{claim}{Claim}
\theoremstyle{definition}
\newtheorem{conjecture}[theorem]{Conjecture}
\newtheorem*{remark}{Remark}
\newcommand{\F}{\mathcal{F}}
\numberwithin{equation}{section}
\allowdisplaybreaks

\begin{document}
\title{\bfseries Cycles in Hamiltonian graphs of minimum degree at least three}
\author{Chengli Li$^{a}$\footnote{Email:  lichengli@m.scnu.edu.cn},  Gexin Yu$^{b}$\footnote{Email: gyu@wm.edu}, 
Bo Zhou$^{a,c}$\footnote{Email:  zhoubo@m.scnu.edu.cn}\\
$^{a}$School of Mathematical Sciences, South China Normal University,\\  Guangzhou 510631, China\\
$^{b}$Department of Mathematics, William \& Mary, Williamsburg, VA 23185, USA\\
$^c$Key Laboratory of Mathematical Foundation and Computation\\ in Nonlinear Sciences of Guangdong Higher Education Institutes,\\ South China Normal University, Guangzhou 510631, China
}

\date{}
\maketitle

\begin{abstract}
	We prove that there is an absolute constant $c>0$ such that every
	Hamiltonian graph of order $n$ and minimum degree at least three
	contains cycles of at least $cn$ distinct lengths.
	This proves the Hamiltonian version of a conjecture of Verstra\"ete,
	strengthens an earlier conjecture of Jacobson and Lehel, and improves
	the bound $n^{1-o(1)}$ of Buci\'c, Gishboliner and Sudakov.
	We also prove the Bondy--Jackson conjecture that every uniquely
	Hamiltonian planar graph has at least two vertices of degree two.
\end{abstract}



\section{Introduction}\label{sec:intro}

All graphs in this paper are finite, simple and undirected.
A Hamilton cycle of a graph $G$ is a cycle containing every vertex
of $G$. A graph is Hamiltonian if it contains a Hamilton cycle,
and uniquely Hamiltonian if it contains exactly one.
The length $\ell(H)$ of a path or cycle $H$ is its number of edges.
The \emph{cycle spectrum} of $G$ is the set
$\mathcal L(G)=\{\ell(C):C\text{ is a cycle of }G\}$.
If $G$ contains a cycle, its circumference $c(G)$ is the length
of a longest cycle in $G$. We write $\delta(G)$ for the minimum
degree of $G$.

A graph of order $n$ is pancyclic if it contains cycles of every
length from $3$ to $n$. Bondy~\cite{Bondy1971} proved that a
Hamiltonian graph of order $n$ with at least $\frac{n^2}{4}$ edges is
pancyclic unless it is the complete bipartite graph with two equal
parts. He later conjectured that many sufficient conditions for
Hamiltonicity also imply pancyclicity, with a small number of
exceptions~\cite{Bondy1975}. Let $\alpha(G)$ denote the independence number of a graph $G$.
Dragani\'c, Munh\'a Correia and Sudakov~\cite{DCS} proved that
a Hamiltonian graph $G$ of order at least $(2+o(1))\alpha(G)^2$
is pancyclic. This bound is asymptotically best possible.
Letzter~\cite{Letzter} proved that every graph $G$ of sufficiently
large order with $\kappa(G)>\alpha(G)$ is pancyclic, where
$\kappa(G)$ denotes the vertex connectivity of $G$.
For results on cycle lengths under
degree, girth or connectivity conditions,
see~\cite{SudakovVerstraete2008,GaoHuoLiuMa2022}.

How many distinct cycle lengths must a sparse Hamiltonian graph
have? In 1999, Jacobson and Lehel conjectured that, for every fixed
integer $d\ge3$, every $d$-regular Hamiltonian graph of order $n$
has $\Omega(n)$ distinct cycle lengths. Gould, Jacobson and Pfender
proved a lower bound of $\Omega(\sqrt n)$ for these graphs
(see~\cite{BGS}). Verstra\"ete~\cite{Verstraete} proposed the
following strengthening (see also~\cite{BGS,GKN}).

\begin{conjecture}[Verstra\"ete~\cite{Verstraete}]\label{conj:verstraete-hamiltonian}
Every Hamiltonian graph of order $n$ with minimum degree at least
three has $\Omega(n)$ distinct cycle lengths.
\end{conjecture}

Gir\~ao, Kittipassorn and Narayanan~\cite{GKN} observed
that their argument using partially ordered sets yields
$\Omega(\sqrt n)$ distinct cycle lengths in every Hamiltonian graph
of order $n$ with minimum degree at least three.
Milans, Pfender, Rautenbach, Regen and West~\cite{Milans} proved that
every Hamiltonian graph with $n$ vertices and $m$ edges has
$\Omega(\sqrt{m-n})$ distinct cycle lengths. This bound is best
possible up to a constant factor. In particular, it gives a sharp
lower bound of order $\sqrt n$ for Hamiltonian graphs of average
degree at least three.

Under the minimum degree condition in
Conjecture~\ref{conj:verstraete-hamiltonian}, Buci\'c, Gishboliner
and Sudakov~\cite{BGS} obtained the stronger bound
\[
|\mathcal L(G)|=\Omega\left(\frac{n}{2^{6\sqrt{\log n\log\log n}}}\right),
\]
where the logarithms are to base two. This gives $n^{1-o(1)}$
distinct cycle lengths. Our first result proves the conjecture.

\begin{theorem}\label{thm:lengths}
There is an absolute constant $c>0$ such that every Hamiltonian
graph $G$ of order $n$ with $\delta(G)\ge3$ satisfies
$|\mathcal L(G)|\ge cn$.
\end{theorem}

Let $xy$ be an edge of a Hamilton cycle $C$ and let $P=C-xy$.
Since $\delta(G)\ge3$, we may choose a chord of $C$ at each
vertex. It suffices to find $(x,y)$-paths of linearly
many lengths using $P$ and these chords, since adding $xy$ to each
path gives a cycle. The main step is Theorem~\ref{thm:two-paths}.
If two vertex-disjoint paths are joined by $m$ edges with distinct
ends on the first path, then there are paths of $\Omega(m)$ distinct
lengths between any given end of one path and any given end of the
other.
Partition $P$ into consecutive subpaths. If at least half of the
vertices have chosen chords joining different subpaths, we apply
the theorem to a suitable pair. Otherwise, we use chords within
the subpaths to find paths of different lengths and join these
paths along $P$.

To prove Theorem~\ref{thm:two-paths}, we use the order of the ends
of the joining edges as in Buci\'c, Gishboliner and Sudakov~\cite{BGS}
(see Lemma~\ref{lem:two-path-diameter}). Following Gir\~ao,
Kittipassorn and Narayanan~\cite{GKN}, we define a partial
order on pairs of subpaths and apply Dilworth's theorem to find
three pairs that occur in opposite orders on the two paths.
Lemma~\ref{lem:joining} allows us to join paths from disjoint pairs
of subpaths, and Lemma~\ref{lem:addition} gives a lower bound on the
number of distinct lengths obtained. We also use Ruzsa's injection
argument~\cite{Ruzsa}.

Verstra\"ete~\cite{Verstraete} conjectured more generally
that every graph $G$ of minimum degree at least three has
$\Omega(c(G))$ distinct cycle lengths.
Our next result shows that the general conjecture does not hold even for
$2$-connected graphs.

\begin{theorem}\label{thm:circumference}
There is a sequence of $2$-connected graphs $G_k$ with
$\delta(G_k)=3$ such that
\[
c(G_k)\longrightarrow\infty,\qquad
\frac{|\mathcal L(G_k)|}{c(G_k)}\longrightarrow0.
\]
\end{theorem}

Narins, Pokrovskiy and Szab\'o~\cite{NPS} used
distances between leaves of trees to construct graphs avoiding certain short cycle lengths.
Our construction uses a theorem of Di Braccio, Katsamaktsis, Ma,
Malekshahian and Zhao~\cite{DB} on such distances. 

Smith (see~\cite{Tutte1946}) proved that every edge of a cubic
graph lies on an even number of Hamilton cycles.
Thomason~\cite{Thomason1978} extended this parity theorem to graphs
in which every vertex has odd degree. In particular, a Hamiltonian
graph in which every vertex has odd degree has a second Hamilton
cycle.
Entringer and Swart~\cite{EntringerSwart} constructed uniquely
Hamiltonian graphs in which every vertex has degree three or four.
Fleischner~\cite{Fleischner} constructed an infinite family of
uniquely Hamiltonian graphs of minimum degree four.
The number of Hamilton cycles has also been studied in several
classes of graphs. See~\cite{Thomassen1996,LiYuZhou} for bipartite
graphs, \cite{HakimiSchmeichelThomassen1979,LoQian2022,LiuWangYu2022,LoZamfirescu2025}
for planar triangulations, and \cite{QiaoZhan2020,LiLiu2026} for threshold graphs.

In 1998, Bondy and Jackson~\cite{BJ} proved that
if an edge $ab$ of a planar graph $G$ is contained in exactly one
Hamilton cycle of $G$, then some vertex in $V(G)\setminus\{a,b\}$
has degree at most three. By choosing $a$ to be a vertex of minimum degree
and $ab$ to be an edge of the unique Hamilton cycle, they deduced
that every uniquely Hamiltonian planar graph has at least two vertices
of degree at most three~\cite{BJ}. They proposed the following
conjecture.

\begin{conjecture}[Bondy and Jackson {\cite{BJ}}]\label{conj:BJ}
Every uniquely Hamiltonian planar graph has at least two vertices of degree two.
\end{conjecture}

Goedgebeur, Meersman and Zamfirescu~\cite{GMZ}
verified Conjecture~\ref{conj:BJ} for graphs of order at most $16$.
They also showed that the conjecture is equivalent to each of the
following statements.
\begin{enumerate}[label=\textup{(\roman*)},leftmargin=*,nosep]
\item Every uniquely Hamiltonian planar graph has a vertex of degree two.
\item\label{it:three-cycles} Every Hamiltonian planar graph of minimum
degree at least three has at least three Hamilton cycles.
\end{enumerate}
Klocker, Fleischner and Raidl~\cite{KFR} proved by computer search that
a uniquely Hamiltonian planar graph of minimum degree at least three
would have order at least $26$.

Deleting an edge $ab$ from a Hamilton cycle leaves a Hamilton
$(a,b)$-path, that is, a spanning path with ends $a$ and $b$.
We prove Conjecture~\ref{conj:BJ} by establishing the following
result on Hamilton paths.

\begin{theorem}\label{thm:path}
Let $G$ be a planar graph of order at least three, and let $a$ and $b$ be
distinct vertices of $G$. If $G$ has a unique Hamilton $(a,b)$-path,
then some vertex in $V(G)\setminus\{a,b\}$ has degree two.
\end{theorem}

In particular, we show that the two vertices of degree two in
Conjecture~\ref{conj:BJ} can be chosen to be nonadjacent if the graph
has order at least four (see Corollary~\ref{cor:BJ}).

We prove Theorem~\ref{thm:lengths} in Section~\ref{sec:hamiltonian},
after establishing the required lemmas in Section~\ref{sec:prelim}.
In Section~\ref{sec:circumference}, we give the construction for
Theorem~\ref{thm:circumference}. We prove Theorem~\ref{thm:path} and
deduce Conjecture~\ref{conj:BJ} in Section~\ref{sec:bondy-jackson}.

For a graph $G$, let $V(G)$ and $E(G)$ denote its vertex set and
edge set, respectively, and let $\deg_G(v)$ denote the degree of a
vertex $v$. For $S\subseteq V(G)$, let $G-S$ denote the graph
obtained from $G$ by deleting the vertices in $S$.
For vertices $u,v$ of a path $P$, let $P[u,v]$ denote the subpath
of $P$ with ends $u$ and $v$.
A chord of a path or cycle is an edge joining two nonconsecutive
vertices of that path or cycle.

\section{Preliminaries}\label{sec:prelim}

For nonempty finite sets $A,B\subseteq\mathbb Z$, let
$A+B=\{a+b:a\in A,\ b\in B\}$ and
$\operatorname{diam}(A)=\max A-\min A$.
We write $A+b$ for $A+\{b\}$.
For a finite set $A\subseteq\mathbb Z$ containing a nonzero integer,
let $\gcd A$ denote the greatest common divisor of the elements of $A$.
If $|A|\ge2$, let $g(A)=\gcd\{a-a' : a,a'\in A\}$.
In particular, $g(A)=\gcd A$ whenever $|A|\ge2$ and $0\in A$.
The sets $A+\min B$ and $\max A+B$ have only the element
$\max A+\min B$ in common. Hence
\begin{equation}\label{eq:sumsets}
|A+B|\ge |A|+|B|-1.
\end{equation}

We use the following special case of Olson's theorem~\cite{Olson1984}
(see also Hamidoune~\cite{Hamidoune2008}).

\begin{lemma}[{Olson~\cite{Olson1984}}]
	\label{lem:olson}
Let $D$ be a subset of a finite cyclic group $W$ with $0\in D$,
and let $K$ be the subgroup generated by $D$.
For every nonempty set $S\subseteq W$,
\[
|S+D|\ge\min\left\{|S+K|,\ |S|+\frac{|D|}{2}\right\}.
\]
\end{lemma}

\begin{lemma}\label{lem:addition}
	Let $A_1,\ldots,A_k$ be nonempty finite sets of integers, and let
	$r_1,\ldots,r_k$ be positive integers. Let $R=\sum_{i=1}^k r_i$
	and suppose that $r_i\le b\le \frac{R}{8}$ for every $i$.
	Let $\rho>0$ and suppose that, for each $i$, at least one of the
	following holds.
	\begin{enumerate}[label=\textup{(\roman*)},nosep]
		\item $|A_i|-1\ge \frac{r_i}{8}$.
		\item $|A_i|\ge\max\{2,\rho r_i\}$, $g(A_i)\in\{1,2\}$ and
		$\operatorname{diam}(A_i)\ge \frac{r_i}{4}$.
	\end{enumerate}
	Then
	\[
	|A_1+\cdots+A_k|-1
	\ge \frac{R}{128}\min\left\{1,\frac{\rho R}{b}\right\}.
	\]
\end{lemma}

\begin{proof}
Let $I=\{i:|A_i|-1\ge \frac{r_i}{8}\}$ and
$J=\{1,\ldots,k\}\setminus I$.
If $\sum_{i\in I}r_i\ge \frac{R}{2}$, then~\eqref{eq:sumsets} gives
\[
|A_1+\cdots+A_k|-1\ge\sum_{i\in I}(|A_i|-1)\ge\frac{R}{16},
\]
as required. We may therefore assume that
$U=\sum_{i\in J}r_i\ge \frac{R}{2}$.

Fix one element from each $A_i$ with $i\in I$. Their sum is fixed,
so it suffices to count the sums from the sets $A_i$ with $i\in J$.
For each $i\in J$, subtract $\min A_i$ from every element of $A_i$. Let $\ell=|J|$.
Relabel the resulting sets
as $B_1,\ldots,B_\ell$, and their corresponding integers as
$r_1,\ldots,r_\ell$, so that $d_1\le\cdots\le d_\ell$, where $d_i=\max B_i$.
By \textup{(ii)}, for each $i$ we have
\begin{equation}\label{eq:normalized}
0\in B_i,\qquad \gcd B_i\in\{1,2\},\qquad
d_i\ge\frac{r_i}{4},\qquad |B_i|-1\ge\frac{\rho r_i}{2}.
\end{equation}
The last inequality follows from $|B_i|\ge2$ and $|B_i|\ge \rho r_i$.

Let $S_0=\{0\}$ and $S_j=B_1+\cdots+B_j$ for $1\le j\le\ell$.
To bound $|S_j|-|S_{j-1}|$, consider the residues of $S_{j-1}$
modulo $d_j$. For each residue class modulo $d_j$ that contains an element of
$S_{j-1}$, let $z$ be the largest element of $S_{j-1}$ in that class. Since $d_j\in B_j$,
the integer $z+d_j$ belongs to $S_j$, and the choice of $z$
gives $z+d_j\notin S_{j-1}$. Since adding $d_j$ preserves the residue modulo $d_j$, the integers
$z+d_j$ obtained from different residue classes are distinct. Moreover, $S_{j-1}\subseteq S_j$ since $0\in B_j$.

Fix $j$ and write $\overline X$ for the set of residues modulo $d_j$
of the integers in $X$. For $i<j$, every element of $B_i$ lies
between $0$ and $d_j$. Thus two distinct elements of $B_i$ have
the same residue only if they are $0$ and $d_j$. In particular,
$|\overline B_i|\ge |B_i|-1$. 
Let $g=\gcd B_i$. By B\'ezout's identity, the subgroup generated
by $\overline B_i$ in $\mathbb Z/d_j\mathbb Z$ is generated by
the residue of $g$. Its order is $\frac{d_j}{\gcd(d_j,g)}$, which is at
least $\frac{d_j}{2}$ since $g\in\{1,2\}$ by~\eqref{eq:normalized}.
Let $K$ be the subgroup generated by $\overline B_i$.
Since $0\in\overline S_{i-1}$, we have
$K\subseteq\overline S_{i-1}+K$ and hence
$|\overline S_{i-1}+K|\ge |K|\ge \frac{d_j}{2}$.
Applying Lemma~\ref{lem:olson} with $S=\overline S_{i-1}$
and $D=\overline B_i$, and using $|\overline B_i|\ge |B_i|-1$,
we obtain
\[
|\overline S_i|\ge
\min\left\{\frac{d_j}{2},\,
|\overline S_{i-1}|+\frac{|B_i|-1}{2}\right\}.
\]

For each $r\in\overline S_{j-1}$, the construction above gives an
element $z+d_j$ of $S_j\setminus S_{j-1}$ with residue $r$ modulo $d_j$.
Since $S_{j-1}\subseteq S_j$, and since $|\overline S_0|=1$, iterating
the preceding bound on $|\overline S_i|$ for $i=1,\ldots,j-1$ gives
\begin{equation}\label{eq:sum-increment}
	|S_j|-|S_{j-1}|
	= |S_j\setminus S_{j-1}|
	\ge |\overline S_{j-1}|
	\ge \min\left\{\frac{d_j}{2},\,
	1+\frac{1}{2}\sum_{i=1}^{j-1}(|B_i|-1)\right\}.
\end{equation}

Let $h$ be the smallest index such that $\sum_{i=1}^h r_i\ge \frac{U}{2}$.
Since $r_h\le b\le \frac{R}{8}\le \frac{U}{4}$, we have
$\sum_{i>h}r_i\ge \frac{U}{4}$. For $j>h$, we have
$\sum_{i<j}r_i\ge \frac{U}{2}$. By~\eqref{eq:normalized}
and~\eqref{eq:sum-increment},
\[
|S_j|-|S_{j-1}|\ge
\min\left\{\frac{r_j}{8},\frac{\rho U}{8}\right\}
\ge \frac{r_j}{8}\min\left\{1,\frac{\rho U}{b}\right\}.
\]
Since $|S_0|=1$ and $S_{j-1}\subseteq S_j$ for every $j$, the
preceding bound gives
\[
	|S_\ell|-1
	=\sum_{j=1}^{\ell}\bigl(|S_j|-|S_{j-1}|\bigr)
	\ge \sum_{j=h+1}^{\ell}\bigl(|S_j|-|S_{j-1}|\bigr)
	\ge \frac{1}{8}\min\left\{1,\frac{\rho U}{b}\right\}
	\sum_{j=h+1}^{\ell}r_j.
\]
Since $\sum_{j=h+1}^{\ell}r_j\ge\frac{U}{4}$ and
$U\ge\frac{R}{2}$, we obtain
\[
|S_\ell|-1
\ge \frac{U}{32}\min\left\{1,\frac{\rho U}{b}\right\}
\ge \frac{R}{128}\min\left\{1,\frac{\rho R}{b}\right\}.
\]
\end{proof}

Two chords of a path $P$ \emph{cross} if their four ends are distinct
and alternate along $P$.

\begin{lemma}\label{lem:noncrossing}
A path $P$ together with $h$ pairwise noncrossing chords contains paths
of at least $h+1$ distinct lengths between its ends.
\end{lemma}

\begin{proof}
	We prove by induction on $h$. If $h=0$, then $P$ itself gives
	the required length. Let $h\ge1$ and assume that the assertion holds
	for $h-1$. Choose one of the $h$ chords, say $uv$, such that
	$\ell(P[u,v])$ is minimum.
	
	We assert that no chord has an end in the interior of $P[u,v]$.
	Suppose to the contrary that a chord $xy$ has an end $x$ in the
	interior of $P[u,v]$. If $y\in V(P[u,v])$, then
	$\ell(P[x,y])<\ell(P[u,v])$, a contradiction to the choice of $uv$.
	Thus $y\notin V(P[u,v])$, so $xy$ and $uv$ cross, a contradiction.
	
	Let $P'$ be the path obtained by replacing $P[u,v]$ with the edge
	$uv$. By the assertion, both ends of each of the other $h-1$ chords
	remain on $P'$. Since $uv$ is the only edge of $P'$ outside $P$,
	these edges are still chords of $P'$. Their ends occur in the same
	order as on $P$, so the chords remain pairwise noncrossing.
	
	By the induction hypothesis, $P'$ together with these chords contains
	paths of at least $h$ distinct lengths between the ends of $P'$.
	These are also the ends of $P$. Since all these paths use only
	vertices of $P'$, their lengths are at most $\ell(P')<\ell(P)$.
Together with $P$, these paths have at least $h+1$ distinct lengths,
as required.
\end{proof}

For the next two lemmas, let $P=x_0x_1\cdots x_s$ and
$Q=y_0y_1\cdots y_t$ be vertex-disjoint paths, each possibly
consisting of a single vertex. Let $F$ be a set of edges between
$P$ and $Q$ whose ends on $P$ are distinct, and let $H$ be the
union of $P$, $Q$ and the edges in $F$. Order $P$ from $x_0$
and $Q$ from $y_0$. We write $(i,j)$ for the edge $x_iy_j\in F$.
Following $P$ from $x_0$ to $x_i$, taking $x_iy_j$ and then
following $Q$ to $y_0$ gives an $(x_0,y_0)$-path of length
$w(i,j)=i+j+1$.

The following lemma refines an argument of Buci\'c, Gishboliner
and Sudakov~\cite{BGS}.

\begin{lemma}\label{lem:two-path-diameter}
Suppose that $|F|=r\ge4$, and let $A$ be the set of lengths of
$(x_0,y_0)$-paths in $H$. Then either $|A|-1\ge \frac{r}{8}$, or
$g(A)\in\{1,2\}$ and $\operatorname{diam}(A)\ge \frac{r-2}{2}$.
\end{lemma}

\begin{proof}
Consider $q$ edges $(i_1,j_1),\ldots,(i_q,j_q)$ of $F$ with
$i_1<\cdots<i_q$ and $j_1>\cdots>j_q$, where $q$ is odd.
We use the following $(x_0,y_0)$-path. For $q=1$, it is
$P[x_0,x_{i_1}]\,x_{i_1}y_{j_1}\,Q[y_{j_1},y_0]$.
For $q\ge3$, it is
\[
P[x_0,x_{i_1}]\,x_{i_1}y_{j_1}\,
Q[y_{j_1},y_{j_2}]\,y_{j_2}x_{i_2}\,
P[x_{i_2},x_{i_3}]\,\cdots\,
x_{i_q}y_{j_q}\,Q[y_{j_q},y_0].
\]
Let $w_h=w(i_h,j_h)=i_h+j_h+1$ for $1\le h\le q$.
Adding the lengths of the subpaths and the $q$ joining edges,
we obtain the path length
\begin{equation}\label{eq:alternating}
	\sum_{h=1}^q(-1)^{h-1}w_h+q-1.
\end{equation}

If each value of $w(i,j)$ occurs on at most two edges of $F$, these
values give at least $\frac{r}{2}$ lengths in $A$. As $r\ge4$, this implies
$|A|-1\ge \frac{r}{8}$. We may therefore assume that three edges have
the same value $w$. List these edges as $x_{i_1}y_{j_1}$, $x_{i_2}y_{j_2}$ and
$x_{i_3}y_{j_3}$ in the order of their ends along $P$, so that
$i_1<i_2<i_3$. Since $i_h+j_h=w-1$ for $h=1,2,3$, their ends
occur in the reverse order along $Q$, that is, $j_1>j_2>j_3$.
The path $P[x_0,x_{i_1}]\,x_{i_1}y_{j_1}\,Q[y_{j_1},y_0]$
has length $w$. The construction above gives another
$(x_0,y_0)$-path using all three edges, and its length is
$w-w+w+2=w+2$ by~\eqref{eq:alternating}.

We now prove that $2\operatorname{diam}(A)\ge r-2$.
Starting with $F'=F$, construct a sequence of groups of one or two
edges as follows. Let $(i,j)$ be the edge of $F'$ with smallest
first index. Among the edges of $F'$ with second index at least
$j$, choose the edge $(i',j')$ with largest first index. Take
$\{(i,j),(i',j')\}$ as the next group. Delete from $F'$ all
edges with first index at most $i'$, and repeat until $F'$ is empty.
If $(i,j)=(i',j')$, this group consists of a single edge. Each edge left after this step
has first index greater than $i'$ and second index less than $j$,
by the choice of $i'$. Consequently, any choice of one edge from each group gives a
sequence with strictly increasing first indices and strictly
decreasing second indices.

Suppose that $k$ groups were formed. For group $h$ let
$a_h=w(i,j)$ and $b_h=w(i',j')$, and let $d_h=b_h-a_h$.
Since $j'\ge j$, we have $d_h\ge i'-i$. The first indices of
the edges deleted at this step are distinct integers in $[i,i']$,
so there are at most $i'-i+1\le d_h+1$ such edges. It follows that
\begin{equation}\label{eq:groups}
r\le k+\sum_{h=1}^k d_h.
\end{equation}
If $k=1$, then $a_1,b_1\in A$ give
$\operatorname{diam}(A)\ge d_1\ge r-1$. Assume that $k\ge2$.

We form two $(x_0,y_0)$-paths using~\eqref{eq:alternating}.
If $k$ is even, use groups $1,\ldots,k-1$ for the first path
and groups $2,\ldots,k$ for the second. If $k$ is odd, use groups
$1,\ldots,k$ for the first path and groups $2,\ldots,k-1$ for
the second. For each path, the number of groups used is odd.
In the order given above, choose one edge from each group,
taking an edge with value $b_h$ if group $h$ is in an odd position
and an edge with value $a_h$ if it is in an even position.

Group $1$ is used only for the first path, where it is in the
first position. Group $k$ is used for only one of the two paths,
where it is in the last position. Both positions are odd, so
these two groups contribute $b_1+b_k$ to the sum of the two
path lengths. For $2\le h\le k-1$, group $h$ is in position $h$
for the first path and in position $h-1$ for the second.
Thus it contributes $b_h$ to one length and $-a_h$ to the other,
for a total of $d_h=b_h-a_h$.

The numbers of joining edges used in the two paths sum to $2k-2$. Hence the sum of the two path lengths is
\[
b_1+b_k+\sum_{h=2}^{k-1}d_h+2k-4
=a_1+a_k+\sum_{h=1}^k d_h+2k-4.
\]
Both path lengths are at most $\max A$, and $a_1,a_k\ge\min A$.
It follows from~\eqref{eq:groups} that
\[
2\operatorname{diam}(A)
\ge \sum_{h=1}^k d_h+2k-4
\ge r+k-4
\ge r-2.
\]
This completes the proof.
\end{proof}

Let $P_i\subseteq P$ and $Q_i\subseteq Q$ be subpaths, and let
$F_i\subseteq F$ be a set of edges between $P_i$ and $Q_i$
for $1\le i\le k$. Suppose the subpaths $P_1,\ldots,P_k$
are pairwise vertex-disjoint and occur in this order along $P$,
starting from $x_0$. Suppose also that $Q_1,\ldots,Q_k$ are
pairwise vertex-disjoint. We say that the pairs $(P_i,Q_i)$ occur in the \emph{same order}
if $Q_1,\ldots,Q_k$ appear in this order along $Q$ from $y_0$,
and in \emph{opposite orders} if they appear in the reverse order.

\begin{lemma}\label{lem:joining}
Let $\mathcal L$ be the set of lengths of $(x_0,y_0)$-paths in $H$,
and let $p=|\mathcal L|$. Suppose that $4\le |F_i|\le b$ for
$1\le i\le k$ and that $R=\sum_{i=1}^k|F_i|\ge64p$.
Assume that one of the following holds.
\begin{enumerate}[label=\textup{(\roman*)},nosep]
\item The pairs occur in opposite orders and $k$ is odd.
\item The pairs occur in the same order, and some edge of $F$ has
its end on $P$ after $P_k$ and its end on $Q$ after $Q_k$.
\end{enumerate}
Then there are subpaths $U_j$ of $P$ and $V_j$ of $Q$, pairwise
vertex-disjoint on each path, and sets $D_j\subseteq F$ of edges between $U_j$ and $V_j$, for
$1\le j\le l$, such that $4\le |D_j|\le b$ and
$\sum_{j=1}^l |D_j|\ge \frac{R}{16}$. Moreover, for each $j$ there are
an end $u_j$ of $U_j$ and an end $v_j$ of $V_j$ with the following
property. If $A_j$ is the set of lengths of $(u_j,v_j)$-paths
in the graph formed by $U_j,V_j$ and $D_j$, then
$c+A_1+\cdots+A_l\subseteq\mathcal L$ for some integer $c$.
\end{lemma}

\begin{proof}
Let $x_i^-,x_i^+$ be the first and last vertices of $P_i$ in the
order from $x_0$, and let $y_i^-,y_i^+$ be the first and last
vertices of $Q_i$ in the order from $y_0$.

Suppose first that \textup{(i)} holds. In the graph formed by
$P_i,Q_i$ and $F_i$, choose a path $L_i$ from $x_i^-$ to $y_i^-$
if $i$ is odd, and from $y_i^+$ to $x_i^+$ if $i$ is even.
Start at $x_0$, follow $P[x_0,x_1^-]$, and traverse
$L_1,\ldots,L_k$ in turn. For $i<k$, the subpath joining $L_i$
to $L_{i+1}$ is $Q[y_i^-,y_{i+1}^+]$ if $i$ is odd and
$P[x_i^+,x_{i+1}^-]$ if $i$ is even.
Since $k$ is odd, $L_k$ ends at $y_k^-$, from which we follow
$Q[y_k^-,y_0]$. See Figure~\ref{fig:disjoint-paths}(a).
Since the pairs are vertex-disjoint and occur in opposite
orders, the concatenation is an $(x_0,y_0)$-path for any choice
of $L_1,\ldots,L_k$. Let
\[
	c={}\ell(P[x_0,x_1^-])+\ell(Q[y_k^-,y_0])
	+\sum_{\substack{1\le i<k\\ i\text{ odd}}}
	\ell(Q[y_i^-,y_{i+1}^+])
	+\sum_{\substack{1\le i<k\\ i\text{ even}}}
	\ell(P[x_i^+,x_{i+1}^-]).
\]
The resulting path has length $c+\sum_{i=1}^k\ell(L_i)$, where
$c$ is independent of the choices of $L_1,\ldots,L_k$.

For $1\le i\le k$, let $(U_i,V_i)=(P_i,Q_i)$ and $D_i=F_i$,
with the ends specified as above. Each choice of one length
from each $A_i$ gives a path of the corresponding length, so
$c+A_1+\cdots+A_k\subseteq\mathcal L$. Since
$\sum_{i=1}^k|D_i|=R$, this proves the assertion in case~\textup{(i)}.

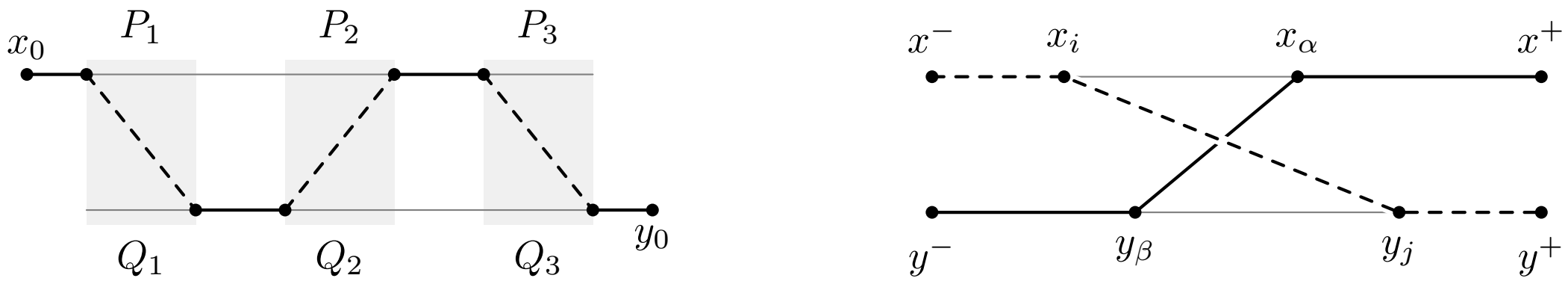
\begin{figure}[htbp]
\centering
\begin{minipage}[t]{.49\linewidth}
\centering
\begin{tikzpicture}[x=.88cm,y=1cm,line cap=round,
  every node/.style={font=\small}]
\foreach \a/\b in {0/1.1,2/3.1,4/5.1}{
  \fill[black!6] (\a,-.13) rectangle (\b,1.33);
}
\draw[gray] (-.6,1.2)--(5.1,1.2) (0,0)--(5.7,0);
\draw[thick] (-.6,1.2)--(0,1.2) (1.1,0)--(2,0)
  (3.1,1.2)--(4,1.2) (5.1,0)--(5.7,0);
\draw[thick,dashed] (0,1.2)--(1.1,0) (2,0)--(3.1,1.2)
  (4,1.2)--(5.1,0);
\foreach \x/\y in {-.6/1.2,0/1.2,1.1/0,2/0,3.1/1.2,4/1.2,5.1/0,5.7/0}
  \fill (\x,\y) circle (1.6pt);
\foreach \x/\i in {.55/1,2.55/2,4.55/3}{
  \node[above] at (\x,1.34) {$P_{\i}$};
  \node[below] at (\x,-.14) {$Q_{\i}$};
}
\node[above] at (-.6,1.2) {$x_0$};
\node[below] at (5.7,0) {$y_0$};
\end{tikzpicture}
\par\small (a) Three pairs in opposite orders.
\end{minipage}\hfill
\begin{minipage}[t]{.49\linewidth}
\centering
\begin{tikzpicture}[x=.9cm,y=1cm,line cap=round,line join=round,
  every node/.style={font=\small}]
\draw[gray] (0,1.2)--(6,1.2) (0,0)--(6,0);
\draw[thick] (0,0)--(2,0)--(3.6,1.2)--(6,1.2);
\draw[thick,dashed,preaction={draw=white,line width=2.8pt}]
  (0,1.2)--(1.3,1.2)--(4.6,0)--(6,0);
\foreach \x/\lab in {0/{x^-},1.3/{x_i},3.6/{x_\alpha},6/{x^+}}{
  \fill (\x,1.2) circle (1.6pt);
  \node[above] at (\x,1.28) {$\lab$};
}
\foreach \x/\lab in {0/{y^-},2/{y_\beta},4.6/{y_j},6/{y^+}}{
  \fill (\x,0) circle (1.6pt);
  \node[below] at (\x,-.08) {$\lab$};
}
\end{tikzpicture}
\par\small (b) Two paths in a recorded pair.
\end{minipage}
\caption{In \textup{(a)}, read $P$ from left to right and $Q$ from
right to left. The dashed paths join $x_1^-$ to $y_1^-$,
$y_2^+$ to $x_2^+$, and $x_3^-$ to $y_3^-$, respectively.
In \textup{(b)}, the dashed path uses a retained edge $x_iy_j$
and the solid path uses the fixed edge $x_\alpha y_\beta$.}
\label{fig:disjoint-paths}
\end{figure}

Now suppose that \textup{(ii)} holds.
Call two edges $(i,j)$ and $(i',j')$ \emph{related} if
$(i-i')(j-j')\le0$. Thus two distinct edges are related precisely
when their ends occur in opposite orders or they have a common
end. Each edge is related to itself. We start with
$D=F_1\cup\cdots\cup F_k$ and repeat the following procedure
until $D$ is empty.

Choose an edge $e=(\alpha,\beta)$ of $D$ related to as many edges
of $D$ as possible. Let $N=\{f\in D:f\text{ is related to }e\}$ and $s=|N|$.
In particular, $e\in N$.  All edges in $N$ belong to the
same $F_i$ as $e$, since edges in different $F_i$ occur in the
same strict order on both paths. Let $x_{i_1}$ and $x_{i_2}$ be the first and last vertices of $P$
incident with edges in $N$. Define $y_{j_1}$ and $y_{j_2}$ on $Q$
in the same way. Let $I=[i_1,i_2]$ and $J=[j_1,j_2]$, and let
\[
P'=P[x_{i_1},x_{i_2}],\qquad Q'=Q[y_{j_1},y_{j_2}].
\]
Delete from $D$ all edges with an end in $V(P')\cup V(Q')$.

We claim that every edge deleted at this step is related to one
of at most four edges of $N$. On $P$, choose edges of $N$ with
first indices $i_1$ and $i_2$, choosing $e$ itself if it has
the required index. Write their second indices as $h_1$ and
$h_2$, respectively. Since both edges are related to $e$,
we have $h_1\ge\beta\ge h_2$. If an edge $(i,j)$ with $i\in I$
were unrelated to both, then $i_1<i<i_2$ and so $h_1<j<h_2$,
a contradiction. The same argument, with $P$ and $Q$
interchanged, gives two edges of $N$ such that every edge with
second index in $J$ is related to at least one of them.
Since every deleted edge has an end on $P'$ or $Q'$, this proves
the claim. By the choice of $e$, each of the at most four edges
chosen above is related to at most $s$ edges of $D$ before the
deletion. Hence at most $4s$ edges are deleted at this step.

We have deleted all edges in $N$ and all edges with an end on $P'$
or $Q'$. Since $\alpha\in I$ and $\beta\in J$, each edge $(i,j)$
left in $D$ has either $i<i_1$ and $j<j_1$, or $i>i_2$ and $j>j_2$.
Edges on different sides are unrelated. Thus at each later step
both subpaths lie before $P',Q'$ or both lie after them. Thus, for any two pairs $(P',Q')$ and $(P'',Q'')$ obtained at
different steps, $V(P')\cap V(P'')=V(Q')\cap V(Q'')=\emptyset$.
Moreover, $P'$ precedes $P''$ along $P$ if and only if $Q'$
precedes $Q''$ along $Q$.
Suppose that the procedure takes $q$ steps. For $1\le t\le q$,
let $e_t$, $N_t$ and $(P'_t,Q'_t)$ be the edge, the edge set and
the pair of subpaths obtained at step $t$, respectively.
Since at most $4|N_t|$ edges are deleted at step $t$, we have
$\sum_{t=1}^q |N_t|\ge \frac{R}{4}$.

For $1\le t\le q$, write $e_t=(\alpha_t,\beta_t)$ and let
$M_t=\{(i,j)\in N_t:j=\beta_t\}$. Let $h=\sum_{t=1}^q |M_t|$.
Each edge $(i,\beta_t)$ in $M_t$ gives a length $i+\beta_t+1$
in $\mathcal L$. For fixed $t$, these lengths are distinct
because the first indices are distinct. Since the pairs of subpaths occur in the same order on $P$ and $Q$,
for any two edges from distinct sets $M_t$, both indices of one
edge are larger than the corresponding indices of the other.
Thus the two edges give distinct path lengths.
Consequently, the edges in $M_1\cup\cdots\cup M_q$ give $h$
distinct lengths in $\mathcal L$, so $h\le p$.
Since $e_t\in M_t$ for
every $t$, we also have $h=\sum_{t=1}^q |M_t|\ge q$.

Each edge $(i,j)$ in $N_t\setminus M_t$ is related to $e_t$
and has no common end with it. Thus these edges split into two
sets, one with $i<\alpha_t$ and $j>\beta_t$, and the other with
$i>\alpha_t$ and $j<\beta_t$. Choose a set of maximum size
among the two. If it has at least four edges, let $D'_t$ be
this set. Otherwise, let $D'_t=\emptyset$.

The chosen set has at least $\frac{|N_t|-|M_t|}{2}$ edges. If it has
at most three edges, then $\frac{|N_t|-|M_t|}{2}\le3$. In either case,
$|D'_t|\ge \frac{|N_t|-|M_t|}{2}-3$. Since
$\sum_{t=1}^q|N_t|\ge \frac{R}{4}$, $q\le h\le p$ and $R\ge64p$, we obtain
\[
\sum_{t=1}^q |D'_t|
\ge \frac{1}{2}\left(\frac{R}{4}-h\right)-3q
\ge \frac{R}{8}-\frac{7p}{2}
\ge \frac{R}{16}.
\]
Each nonempty $D'_t$ has at least four edges by construction
and at most $b$ edges since $D'_t\subseteq N_t\subseteq F_i$
for some $i$.

Fix $t$ with $D'_t\ne\emptyset$ and write $D'=D'_t$,
$P'=P'_t$, $Q'=Q'_t$ and $e_t=(\alpha,\beta)$.
Let $x^-,x^+$ be the first and last vertices of $P'$, respectively,
and define $y^-,y^+$ on $Q'$ in the same way.
Suppose that $i<\alpha$ and $j>\beta$ for every $(i,j)\in D'$.
Let $i_*$ be the largest first index and $j_*$ the smallest second
index of an edge in $D'$. Let $U=P[x^-,x_{i_*}]$ and
$V=Q[y_{j_*},y^+]$. All edges of $D'$ join $U$ and $V$.
Since $i_*<\alpha$ and $j_*>\beta$, every $(x^-,y^+)$-path
in the graph formed by $U,V$ and $D'$ is vertex-disjoint from
the fixed path $Q[y^-,y_\beta]\,y_\beta x_\alpha\,P[x_\alpha,x^+]$.
See Figure~\ref{fig:disjoint-paths}(b).
The case $i>\alpha$ and $j<\beta$ for every $(i,j)\in D'$ is
symmetric under reversal of both $P'$ and $Q'$. In this case, every $(x^+,y^-)$-path in the graph formed by
$U,V$ and $D'$ is vertex-disjoint from the fixed path
$P[x^-,x_\alpha]\,x_\alpha y_\beta\,Q[y_\beta,y^+]$.

Let $t_1,\ldots,t_l$ be the indices with $D'_{t_j}\ne\emptyset$,
ordered so that $P'_{t_1},\ldots,P'_{t_l}$ occur in this order along
$P$. The subpaths $Q'_{t_1},\ldots,Q'_{t_l}$ occur in the same order
along $Q$. For each $j$, let $a_j^-,a_j^+$ be the first and last
vertices of $P'_{t_j}$, and let $b_j^-,b_j^+$ be the first and
last vertices of $Q'_{t_j}$.

For each $j$, let $D_j=D'_{t_j}$, and let $U_j$ and $V_j$
be the subpaths constructed for $t=t_j$. For convenience,
we relabel the indices of the ends of $e_{t_j}$ by writing
$e_{t_j}=x_{\alpha_j}y_{\beta_j}$.
If every edge in $D_j$ has its end on $P$ before $x_{\alpha_j}$
and its end on $Q$ after $y_{\beta_j}$, choose any
$(a_j^-,b_j^+)$-path in the graph formed by $U_j,V_j$ and $D_j$
as $L_j$, and let
\[
L'_j=Q[b_j^-,y_{\beta_j}]\,y_{\beta_j}x_{\alpha_j}\,
P[x_{\alpha_j},a_j^+].
\]
In the other case, choose any $(b_j^-,a_j^+)$-path in the graph
formed by $U_j,V_j$ and $D_j$ as $L'_j$, and let
\[
L_j=P[a_j^-,x_{\alpha_j}]\,x_{\alpha_j}y_{\beta_j}\,
Q[y_{\beta_j},b_j^+].
\]
By the construction of $U_j$ and $V_j$, the two paths are
vertex-disjoint in either case.
We form the paths
\[
\begin{aligned}
	R_x &=
	P[x_0,a_1^-]\,L_1\,Q[b_1^+,b_2^-]\,L'_2\,
	P[a_2^+,a_3^-]\,L_3\,\cdots,\\
	R_y &=
	Q[y_0,b_1^-]\,L'_1\,P[a_1^+,a_2^-]\,L_2\,
	Q[b_2^+,b_3^-]\,L'_3\,\cdots,
\end{aligned}
\]
where each concatenation stops after the local path in the last
pair. Since the subpaths occur in the same order on $P$ and $Q$,
the two paths $R_x$ and $R_y$ are vertex-disjoint.

By \textup{(ii)}, choose an edge $xy\in F$ with $x$ after $a_l^+$
on $P$ and $y$ after $b_l^+$ on $Q$. Write $\overleftarrow{R_y}$ for $R_y$ traversed
from its last vertex to $y_0$. The resulting $(x_0,y_0)$-path is
\[
\begin{cases}
	R_x\,P[a_l^+,x]\,xy\,Q[y,b_l^+]\,\overleftarrow{R_y},
	& \text{if $l$ is even},\\
	R_x\,Q[b_l^+,y]\,yx\,P[x,a_l^+]\,\overleftarrow{R_y},
	& \text{if $l$ is odd}.
\end{cases}
\]
The connecting subpaths and one local path in each pair are fixed.
Thus, if the other local path in pair $j$ has length $s_j\in A_j$,
the resulting path has length $c+\sum_{j=1}^l s_j$, where $c$ is
the total length of the fixed parts, including $xy$. The local
paths can be chosen independently, so
$c+A_1+\cdots+A_l\subseteq\mathcal L$, as required.
\end{proof}

\begin{lemma}\label{lem:ordered-edges}
	Let $X_1,\ldots,X_s$ be vertex-disjoint subpaths of a path $X$,
	in order along $X$, and let $Y_1,\ldots,Y_t$ be vertex-disjoint
	subpaths of a path $Y$ disjoint from $X$, in order along $Y$.
	Let $e_1,\ldots,e_M$ be distinct edges, where $e_h$ joins
	$X_{i_h}$ to $Y_{j_h}$. Suppose that
	$i_1\le\cdots\le i_M$ and $j_1\le\cdots\le j_M$, and that
	each $X_i$ and each $Y_j$ contains an end of at most $d$ of
	these edges, where $d$ is a positive integer.
	
	Then there are pairwise vertex-disjoint subpaths $U_1,\ldots,U_k$
	of $X$ and pairwise vertex-disjoint subpaths $V_1,\ldots,V_k$
	of $Y$, occurring in this order along $X$ and $Y$, respectively.
	For each $i$, we can choose $d$ of the given edges joining $U_i$
	to $V_i$, and $kd\ge\frac{M-d}{2}$.
\end{lemma}

\begin{proof}
	Divide $e_1,\ldots,e_M$ into consecutive blocks of $d$ edges,
	leaving fewer than $d$ edges at the end. Select the first full
	block, the third full block, and so on. For the $i$th selected
	block, let $U_i$ and $V_i$ be the shortest subpaths of $X$ and
	$Y$, respectively, containing the ends of its edges on that path.
	
	The edges with an end in a given $X_j$ occur consecutively in
	$e_1,\ldots,e_M$ because $i_1\le\cdots\le i_M$, and there are at
	most $d$ such edges by hypothesis. A full block of $d$ edges
	separates any two consecutive selected blocks, so no $X_j$
	contains ends of edges from two selected blocks. For two
	consecutive selected blocks, the largest $i_h$ in the first
	is therefore smaller than the smallest $i_h$ in the second.
	Hence $U_1,\ldots,U_k$ are pairwise vertex-disjoint and occur
	in this order along $X$. The same argument applies to
	$V_1,\ldots,V_k$ along $Y$.
	
	Let $r<d$ be the number of edges after the last full block.
	Since we select at least half of the full blocks and each full
	block has $d$ edges, we have
	$kd\ge\frac{M-r}{2}\ge\frac{M-d}{2}$.
\end{proof}

We use the following consequence of Dilworth's theorem~\cite{Dilworth}.

\begin{lemma}[{Dilworth~\cite{Dilworth}}]\label{lem:dilworth}
	If a finite partially ordered set has no antichain of size three,
	then it can be partitioned into at most two chains.
\end{lemma}

%\Needspace{9\baselineskip}
\section{Cycle lengths in Hamiltonian graphs}\label{sec:hamiltonian}

\begin{theorem}\label{thm:two-paths}
There is an absolute constant $a>0$ with the following property.
Let $P$ and $Q$ be vertex-disjoint paths, and specify one end of each.
Either path may consist of a single vertex. Let $F$ be a set of
$m\ge1$ edges between $P$ and $Q$ with distinct ends on $P$.
Then the graph formed by $P,Q$ and $F$ contains paths of at least
$am$ distinct lengths between the specified ends.
\end{theorem}

\begin{proof}
Let $f(\beta)=\frac{\beta^2}{2^{18}}$ for $0<\beta\le1$.
Choose an integer $K\ge16$ such that
$\frac{2}{K}\le f(\frac{1}{16})$, and let $\gamma=\frac{1}{4K^2}$.
Choose an integer $K'\ge2$ such that $\frac{2}{K'}\le f(\frac{\gamma}{8})$,
and let $a=\frac{\gamma^2}{2^{13}K'}$. In particular,
$4Ka<1$ and $a\le 2^{-13}\min\{\frac{1}{16},\frac{\gamma}{8}\}$.

Suppose to the contrary that the theorem fails for this choice of $a$.
Choose $P,Q$ and $F$ such that $m=|F|$ is as small as possible
among all counterexamples. Write $P=x_0x_1\cdots x_s$ and
$Q=y_0y_1\cdots y_t$, where $x_0$ and $y_0$ are the specified ends.
Let $\mathcal A$ be the set of lengths of $(x_0,y_0)$-paths
in $P\cup Q\cup F$, and let $p=|\mathcal A|$. Then
$1\le p<am$, so $m>\frac{1}{a}>\max\{4K,K'\}$. By the minimality of $m$, the theorem holds for any two
vertex-disjoint paths joined by $r$ edges with $1\le r<m$,
where each vertex of the first path is incident with at most
one of these edges.

\begin{claim}\label{cl:small-pairs}
Let $0<\beta\le1$ and $a\le\frac{\beta}{2^{13}}$. Let $P'\subseteq P$
and $Q'\subseteq Q$ be subpaths, let $F'\subseteq F$ be a set of
edges between them, and specify one end of each subpath.
Let $D$ be the set of path lengths between these ends in
$P'\cup Q'\cup F'$. Suppose that $|D|\le p$. Order $P'$ and $Q'$ from their specified ends.
There is no family of pairs of subpaths of $P',Q'$, vertex-disjoint
on each path and occurring in the same or opposite orders, whose
respective sets $F_i\subseteq F'$ of joining edges satisfy
\[
4\le |F_i|\le f(\beta)m\quad\text{for all }i,
\qquad \sum_i|F_i|\ge\beta m.
\]
\end{claim}

\begin{proof}
	Suppose that such a family exists. List its pairs in their order
	along $P'$. If the pairs occur in the same order along $P'$ and
	$Q'$, fix one of the selected edges of the last pair and remove
	that pair from the family. The ends of the fixed edge lie after
	all the remaining subpaths on $P'$ and $Q'$, respectively.
	If the pairs occur in opposite orders and their number is even,
	remove the last pair along $P'$.
	
	Let $R_0$ be the total number of selected edges in the remaining
	pairs. Since at most one pair was removed and each pair contains
	at most $f(\beta)m$ selected edges, we have
	$R_0\ge\beta m-f(\beta)m\ge\frac{\beta m}{2}$.
	Since $a\le\frac{\beta}{2^{13}}$, we also have
	$64|D|\le64p<64am\le R_0$.
	
	We can therefore apply Lemma~\ref{lem:joining} to
	$P'\cup Q'\cup F'$. It gives $l$ pairs of subpaths with $r_i$
	selected edges joining the subpaths of the $i$th pair and one
	specified end on each subpath. Let $A_i$ be the set of lengths
	of paths between these two ends in the graph formed by the two
	subpaths and their $r_i$ selected edges. The lemma gives an integer
	$c_0$ such that $c_0+A_1+\cdots+A_l\subseteq D$. Moreover,
	$4\le r_i\le f(\beta)m$ for every $i$, and
	$R=\sum_{i=1}^l r_i\ge\frac{R_0}{16}\ge\frac{\beta m}{32}$.

We apply Lemma~\ref{lem:addition} to these sets with $\rho=a$ and
$b=f(\beta)m$. The bound on $r_i$ gives $r_i\le b$, and
$b=\frac{\beta^2m}{2^{18}}\le\frac{\beta m}{256}\le \frac{R}{8}$.
Next, $r_i<m$, so the choice of $m$ gives $|A_i|\ge ar_i$.
If $|A_i|-1<\frac{r_i}{8}$, Lemma~\ref{lem:two-path-diameter} gives
$g(A_i)\in\{1,2\}$ and $\operatorname{diam}(A_i)\ge \frac{r_i}{4}$.
In particular $|A_i|\ge2$.
Since $|A_1+\cdots+A_l|\le |D|\le p$, the conclusion of
Lemma~\ref{lem:addition} gives
\[
p\ge \frac{R}{128}\min\left\{1,\frac{aR}{b}\right\}
 \ge \frac{\beta m}{2^{12}}
       \min\left\{1,\frac{2^{13}a}{\beta}\right\}
 =2am.
\]
The equality follows from $a\le\frac{\beta}{2^{13}}$. This contradicts
$p<am$.
\end{proof}

We next show that there are three pairs of subpaths in opposite
orders, each with at least $\gamma m$ joining edges.
Let $b=\lceil \frac{m}{K}\rceil$. Each vertex $y_j$ of $Q$ is incident
with at most $p$ edges of $F$, since distinct edges $x_i y_j$ give
distinct path lengths $i+j+1$ in $\mathcal A$.

Partition each of $P$ and $Q$ into consecutive vertex-disjoint
subpaths as follows. 
Order each of $P$ and $Q$ from its specified end. At each step, let $v$ be the first vertex of the remaining path
and choose the shortest subpath starting at $v$ that contains
ends of at least $b$ edges of $F$. Repeat until fewer
than $b$ edges of $F$ have an end on the remaining path.
If any vertices remain, let $Y$ be the subpath they form.
If an edge of $F$ has an end on $Y$, use $Y$ as the last
subpath. Otherwise, extend the preceding subpath to include $Y$.

If there are $q$ subpaths on either path, the first $q-1$ account
for at least $b$ edges each and the last accounts for at least
one. Thus $m\ge(q-1)b+1$, so
$q\le\left\lceil\frac{m}{b}\right\rceil\le K$.
 On $P$ each vertex is incident
with at most one edge of $F$, so each subpath is incident with at
most $b$ such edges. On $Q$ there are fewer than $b$ edges before
the vertex where a subpath first reaches $b$, and this vertex adds
at most $p$ edges. Thus every subpath on $Q$ is incident with at
most $b+p-1$ edges. Let $b'=b+p$. Since $m>4K$, $1<am$ and
$4Ka<1$, we have $4\le b'<\frac{m}{K}+2am<\frac{2m}{K}$.

List the subpaths of the two partitions as $P_1,\ldots,P_{k_1}$
and $Q_1,\ldots,Q_{k_2}$, starting from $x_0$ and $y_0$,
respectively. Call $(P_i,Q_j)$ a large pair if at least $\gamma m$
edges of $F$ join $P_i$ to $Q_j$. The pairs that are not large
contain fewer than $K^2\gamma m=\frac{m}{4}$ edges in total. Hence more
than $\frac{3m}{4}$ edges belong to large pairs.

Partially order the large pairs by setting
$(P_i,Q_j)\preceq(P_{i'},Q_{j'})$ if $i\le i'$ and $j\le j'$.
By the definition of $\preceq$, any two distinct pairs
$(P_i,Q_j)$ and $(P_{i'},Q_{j'})$ in an antichain satisfy
$(i-i')(j-j')<0$. Hence the pairs of an antichain can be indexed
so that $i_1<\cdots<i_r$ and $j_1>\cdots>j_r$. In particular,
an antichain of size three gives the required three pairs in
opposite orders. Suppose that there is no such antichain. By Lemma~\ref{lem:dilworth},
the large pairs can be partitioned into at most two chains. One chain contains more than $\frac{3m}{8}$
joining edges. 
Order these edges so that the edges joining the subpaths of
each pair precede those of every later pair in the chain.
In this order, the subpath indices on both $P$ and $Q$ are
nondecreasing. Each subpath contains an end of at most $b'$
edges of $F$, so the same bound holds for these edges. Lemma~\ref{lem:ordered-edges}
with $d=b'$ therefore gives pairs of subpaths in the same order,
vertex-disjoint on each path, with $b'$ selected edges per pair.
Since $b'<\frac{2m}{K}$ and $K\ge16$, the total number of selected
edges is at least $\frac{1}{2}(\frac{3m}{8}-b')\ge\frac{m}{16}$.
As $4\le b'\le f(\frac{1}{16})m$, this contradicts
Claim~\ref{cl:small-pairs} with $P'=P$, $Q'=Q$, $F'=F$,
$D=\mathcal A$ and $\beta=\frac{1}{16}$.

Choose three large pairs in opposite orders, and denote them by
$(P'_1,Q'_1),(P'_2,Q'_2),(P'_3,Q'_3)$ in their order on $P$.
For $h=1,2,3$, let $H_h$ consist of $P'_h,Q'_h$ and the edges
of $F$ between them. Let $x_h^-,x_h^+$ be the first and last
vertices of $P'_h$ on $P$, and define $y_h^-,y_h^+$ on $Q$
similarly. Choose a fixed $(y_2^+,x_2^+)$-path in $H_2$.
Any $(x_1^-,y_1^-)$-path in $H_1$ and any
$(x_3^-,y_3^-)$-path in $H_3$ can be joined to this fixed path
using $Q[y_1^-,y_2^+]$ and $P[x_2^+,x_3^-]$. Adding $P[x_0,x_1^-]$ and $Q[y_3^-,y_0]$ gives an $(x_0,y_0)$-path,
as shown in Figure~\ref{fig:disjoint-paths}(a).
Indeed, the three pairs occur in the order $1,2,3$ on $P$ and
$3,2,1$ on $Q$, so the interiors of the four connecting subpaths are pairwise
vertex-disjoint and lie outside all three pairs.
Let $b_0$ be the sum of the lengths of these four subpaths and
the fixed path in $H_2$. Let $A$ and $D_3$ be the sets of path
lengths between the specified ends $x_1^-,y_1^-$ in $H_1$ and
$x_3^-,y_3^-$ in $H_3$, respectively. We have
$A+D_3+b_0\subseteq\mathcal A$. Since $H_1$ has at least
$\gamma m$ joining edges and fewer than $m$, the choice of $m$
gives
\begin{equation}\label{eq:large-length-set}
|A|\ge a\gamma m.
\end{equation}

Write $u_0,u_1,\ldots$ for the vertices of $P'_3$ in order from
$x_3^-$, and $v_0,v_1,\ldots$ for the vertices of $Q'_3$ in order
from $y_3^-$. Write $(i,j)$ for the edge $u_i v_j$.
List the joining edges of $H_3$ in increasing order of $i$ and
divide the list into groups of $d=\lceil \frac{m}{K'}\rceil$ consecutive
edges, with a possibly smaller last group. There are at most $K'$
groups. For each group $h$, let $E_h$ be the set of edges $(i,j)$ in
that group for which an earlier group contains an edge with
second index $j'>j$ and a later group contains an edge with
second index $j''>j$. Thus $E_h=\emptyset$ for the first and
last groups.

Fix $h$ with $E_h\ne\emptyset$. Among all edges in earlier
groups choose $(i^-,j^-)$ with $j^-$ largest, and among all edges
in later groups choose $(i^+,j^+)$ with $j^+$ largest.
These two edges depend only on $h$. Every $(i,j)\in E_h$ satisfies
$i^-<i<i^+$ and $j<\min\{j^-,j^+\}$. The path $P'_3[u_0,u_i]u_i v_jQ'_3[v_j,v_0]$ has length
$i+j+1$, so $i+j+1\in D_3$.
The three edges give the $(v_0,u_0)$-path
\[
Q'_3[v_0,v_j]\,v_ju_i\,
P'_3[u_i,u_{i^+}]\,u_{i^+}v_{j^+}\,
Q'_3[v_{j^+},v_{j^-}]\,v_{j^-}u_{i^-}\,
P'_3[u_{i^-},u_0]
\]
shown in Figure~\ref{fig:difference-path}. Indeed, the two
subpaths on $P'_3$ have disjoint index intervals
$[0,i^-]$ and $[i,i^+]$. The two subpaths on $Q'_3$ also have
disjoint index intervals, since $j<\min\{j^-,j^+\}$.
The length of this path is $j-i+b_h$, where
$b_h=i^-+i^++|j^--j^+|+3$. The formula also holds if
$j^+=j^-$, when $Q'_3[v_{j^+},v_{j^-}]$ is a single vertex.

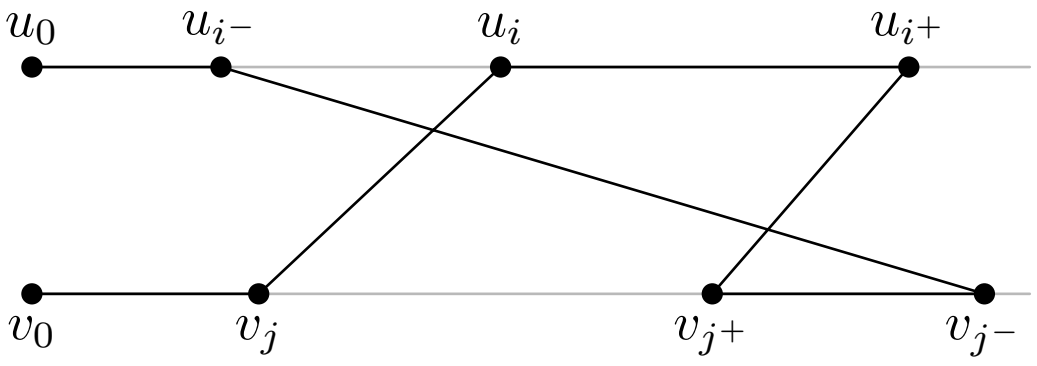
\begin{figure}[htbp]
\centering
\begin{tikzpicture}[x=1cm,y=1cm,line width=.5pt,
  line cap=round,line join=round,every node/.style={font=\small}]
\draw[gray!55] (0,1.5)--(6.6,1.5) (0,0)--(6.6,0);
\draw (0,0)--(1.5,0)--(3.1,1.5)--(5.8,1.5)
  --(4.5,0)--(6.3,0)--(1.25,1.5)--(0,1.5);
\foreach \x/\lab in {0/{u_0},1.25/{u_{i^-}},3.1/{u_i},5.8/{u_{i^+}}}{
  \fill (\x,1.5) circle (2pt);
  \node[above,inner sep=4pt] at (\x,1.5) {$\lab$};
}
\foreach \x/\lab in {0/{v_0},1.5/{v_j},4.5/{v_{j^+}},6.3/{v_{j^-}}}{
  \fill (\x,0) circle (2pt);
  \node[below,inner sep=4pt] at (\x,0) {$\lab$};
}
\end{tikzpicture}
\caption{The $(v_0,u_0)$-path using the three edges
$(i,j)$, $(i^+,j^+)$ and $(i^-,j^-)$ when $j^-\ge j^+$.}
\label{fig:difference-path}
\end{figure}

For fixed $h$, define $\phi_h\colon E_h\times A\to
\mathcal A\times\mathcal A$ by
\[
\phi_h((i,j),z)
=\bigl(z+b_0+i+j+1,\ z+b_0+j-i+b_h\bigr).
\]
Both coordinates lie in $\mathcal A$, since $i+j+1$ and
$j-i+b_h$ belong to $D_3$ and $A+D_3+b_0\subseteq\mathcal A$.
Suppose that $\phi_h((i,j),z)=\phi_h((i',j'),z')$.
Subtracting the second coordinate from the first gives
$2i+1-b_h=2i'+1-b_h$, so $i=i'$. Since the joining edges
have distinct ends on $P'_3$, the two edges coincide and
hence $j=j'$. Equality of the first coordinates now gives
$z=z'$. Thus $\phi_h$ is injective.
Since $\phi_h$ is injective, $|E_h|\,|A|\le p^2$.
By~\eqref{eq:large-length-set}, we have $|A|\ge a\gamma m$.
Together with $p<am$, this gives
\begin{equation}\label{eq:discarded-edges}
	|E_h|\le\frac{p^2}{|A|}
	\le\frac{p^2}{a\gamma m}<\frac{am}{\gamma}.
\end{equation}
This bound also holds if $E_h=\emptyset$.

We now delete the edges in $\bigcup_h E_h$ and partition the
remaining edges into two classes. The first class consists of
the edges $(i,j)$ for which every edge in the original groups
preceding the group of $(i,j)$ has second index at most $j$.
The second class consists of the other remaining edges.

For each edge $(i,j)$ in the second class, some earlier group
originally contained an edge with second index greater than $j$.
Since $(i,j)$ remains, the definition of $E_h$ implies that every
edge originally in a later group has second index at most $j$. By~\eqref{eq:discarded-edges}
we deleted fewer than $\frac{K'am}{\gamma}$ of the at least $\gamma m$
joining edges of $H_3$. Thus the larger class has
\[
M\ge\frac{\gamma m-\frac{K'am}{\gamma}}{2}
=\frac{1-2^{-13}}{2}\,\gamma m>\frac{3\gamma m}{8}
\]
edges.

For each original group, take the subpath of $P'_3$ between
the first and last ends of its edges on $P'_3$. Since the
groups were formed from consecutive edges in increasing order
of $i$, these subpaths are pairwise vertex-disjoint and occur
along $P'_3$ in the order of the groups.
On $Q'_3$, use the single vertices $v_j$ as subpaths. Order
$Q'_3$ by increasing $j$ if the first class was chosen and by
decreasing $j$ if the second class was chosen. Order the $M$
chosen edges by their original group indices, and within each
group order them by their ends on $Q'_3$ in the chosen direction.

Let $(i,j)$ and $(i',j')$ be two chosen edges, with $(i,j)$ in
an earlier group than $(i',j')$. In the first class, the
condition on $(i',j')$ gives $j\le j'$. In the second class,
the condition on $(i,j)$ gives $j\ge j'$. Thus the subpath
indices of the ends are nondecreasing on both paths in their
chosen orders.

Each of the subpaths chosen on $P'_3$ contains an end of at most
$d$ of the $M$ edges, since its original group has at most $d$
edges. Each singleton subpath $v_j$ on $Q'_3$ is incident with
at most $p<am<\frac{m}{K'}\le d$ of these edges. We may therefore
apply Lemma~\ref{lem:ordered-edges} in the chosen orders. It gives
pairs of subpaths that are vertex-disjoint on each path, with
$d$ selected edges per pair and at least $\frac{M-d}{2}$ selected
edges in total. Since we reverse the order on $Q'_3$ only for
the second class, the pairs occur in the same order for the first
class and in opposite orders for the second, when read in the
original directions.

Let $\beta=\frac{\gamma}{8}$. By the choices of $a$ and $K'$ and
the bound $m>\frac{1}{a}$, we have
$4\le d\le\frac{2m}{K'}\le f(\beta)m<\beta m$.
Since $M>3\beta m$, the pairs contain more than $\beta m$
selected edges in total.
Fix $z\in A$. The inclusion $D_3+(b_0+z)\subseteq\mathcal A$
gives $|D_3|\le p$. Also, $a\le\frac{\beta}{2^{13}}$ by the choice
of $a$. Thus Claim~\ref{cl:small-pairs}, applied to $H_3$ with
specified ends $x_3^-,y_3^-$ and length set $D_3$, rules out the
family of pairs just constructed, a contradiction.

This completes the proof.
\end{proof}

\begin{proof}[\normalfont\bfseries Proof of Theorem~\ref{thm:lengths}]
Let $C$ be a Hamilton cycle of $G$, choose an edge $xy\in E(C)$
and let $P_0=C-xy$. Since $\delta(G)\ge3$, every vertex is incident
with an edge outside $C$. Choose one such edge $vv^*$ at each
vertex $v$.

For each subpath $P'$ of $P_0$, let $S(P')=\{v\in V(P'):v^*\in V(P')\}$
and let $H(P')$ be the graph formed by $P'$ and the chords $vv^*$
with $v\in S(P')$. Let $A(P')$ be the set of all differences
$\ell(P')-\ell(Q)$, where $Q$ is a path in $H(P')$ joining the ends
of $P'$. Taking $Q=P'$ gives $0\in A(P')$. If $S(P')\ne\emptyset$,
using a single chosen chord gives a positive element of $A(P')$.

Let $a$ be the constant in Theorem~\ref{thm:two-paths}, with
$a\le1$, and let $K_0=2048$ and $c=\frac{a}{4K_0^2}$.
Adding $xy$ to each $(x,y)$-path in $H(P_0)$ gives a cycle in $G$.
Since $S(P_0)=V(G)$, it suffices to show that $|A(P_0)|-1\ge cn$.

Suppose otherwise. Choose a shortest subpath $P$ of $P_0$ such
that $|A(P)|-1<c|S(P)|$. Write $P=v_0v_1\cdots v_s$, $S=S(P)$,
$m=|S|$ and $A=A(P)$.
Then $S\ne\emptyset$, so $1\le |A|-1<cm$ and
$m>\frac{1}{c}\ge4K_0^2$. Partition $P$ into consecutive vertex-disjoint
subpaths $P_1,\ldots,P_{K_0}$, each containing either
$\lfloor \frac{m}{K_0}\rfloor$ or $\lceil \frac{m}{K_0}\rceil$ vertices of $S$.
For $1\le i,j\le K_0$, let
\[
S_{ij}=\{v\in S\cap V(P_i):v^*\in V(P_j)\}.
\]
Each vertex of $S$ belongs to exactly one of these sets.

Suppose first that $\sum_{i\ne j}|S_{ij}|\ge \frac{m}{2}$. Then
some pair $i\ne j$ satisfies $|S_{ij}|\ge \frac{m}{2K_0^2}$.
The chords $vv^*$ with $v\in S_{ij}$ join $P_i$ to $P_j$ and
have pairwise distinct ends on $P_i$. Let $x'$ be the first vertex
of $P_{\min\{i,j\}}$ and $y'$ the last vertex of $P_{\max\{i,j\}}$
in the order along $P$ from $v_0$. By Theorem~\ref{thm:two-paths},
the two subpaths and these chords contain $(x',y')$-paths of at least
$a|S_{ij}|$ distinct lengths. Extending each of them by $P[v_0,x']$
and $P[y',v_s]$ adds the same length. Consequently
$|A|\ge a|S_{ij}|\ge2cm$, contrary to $|A|<1+cm<2cm$.

We may therefore assume that $\sum_i|S_{ii}|>\frac{m}{2}$.
Let $I=\{i:S_{ii}\ne\emptyset\}$. For $i\in I$, let
$r_i=|S_{ii}|$ and $A_i=A(P_i)$. Since $S_{ii}=S(P_i)$ and
$P_i$ is a proper subpath of $P$, the choice of $P$ gives
$|A_i|\ge1+cr_i$. Replacing each $P_i$, $i\in I$, by a path in
$H(P_i)$ joining its ends gives a $(v_0,v_s)$-path in $H(P)$.
The numbers of omitted vertices add, so
$\sum_{i\in I}A_i\subseteq A$.

We verify the remaining hypotheses of Lemma~\ref{lem:addition}.
Fix $i\in I$ with $|A_i|-1<\frac{r_i}{8}$.
Let $Q$ be a shortest path in $H(P_i)$ joining the ends of $P_i$,
and let $w=|V(P_i)\setminus V(Q)|=\max A_i$.
For each $v\in S_{ii}\cap V(Q)$, we have
$\deg_{H(P_i)}(v)>\deg_{P_i}(v)=\deg_Q(v)$. Since $Q$ is an induced
path, $v$ has a neighbour outside $Q$. On the other hand, any vertex
outside $Q$ has at most three neighbours on $Q$. Indeed, if two
of its neighbours are at distance at least three along $Q$, the
subpath between them can be replaced by a path of length two.
Thus $r_i\le3w+w=4w$, so $\operatorname{diam}(A_i)\ge\frac{r_i}{4}$.

Suppose that $g=g(A_i)>2$. Since $0\in A_i$, every element of $A_i$
is divisible by $g$. Write $P_i=u_0u_1\cdots u_t$. For each chosen
chord $u_ju_k$ of $P_i$ with $j<k$, we have $k-j-1\in A_i$.
If $u_ju_k$ and $u_pu_q$ are two such chords with $j<p<k<q$, the path
\[
P_i[u_0,u_j]\,u_ju_k\,P_i[u_k,u_p]\,u_pu_q\,P_i[u_q,u_t]
\]
omits $(p-j-1)+(q-k-1)$ vertices of $P_i$. Subtracting this
number from $(k-j-1)+(q-p-1)$ shows that $g$ divides $2(k-p)$.
Since $k\equiv j+1\pmod g$, we have $2p\equiv 2j+2\pmod g$.

Consider the graph with vertex set $\mathbb Z/g\mathbb Z$ in which
two residues are adjacent if their difference is $2$ or $-2$ modulo
$g$. It has maximum degree at most two and hence has a proper
colouring with at most three colours. Give each chosen chord
$u_ju_k$ with $j<k$ the colour of the residue $2j$. The congruence
just proved shows that crossing chords receive different colours.
Since at least $\frac{r_i}{2}$ distinct chords were chosen, some
colour class contains at least $\frac{r_i}{6}$ pairwise noncrossing
chords. Lemma~\ref{lem:noncrossing} gives $|A_i|\ge1+\frac{r_i}{6}$,
a contradiction. Thus $g(A_i)\in\{1,2\}$.

Let $R=\sum_{i\in I}r_i>\frac{m}{2}$ and $b=\frac{2m}{K_0}$. For each
$i\in I$, we have $1\le r_i\le\lceil \frac{m}{K_0}\rceil\le b\le\frac{R}{8}$.
Hence Lemma~\ref{lem:addition} with $\rho=c$ gives
\[
|A|-1\ge\left|\sum_{i\in I} A_i\right|-1
\ge \frac{R}{128}\min\left\{1,\frac{cR}{b}\right\}
\ge \frac{m}{256}\min\left\{1,\frac{cK_0}{4}\right\}
=2cm.
\]
Here $\frac{cK_0}{4}=\frac{a}{16K_0}<1$ and $K_0=2048$. This contradicts $|A|-1<cm$.
\end{proof}

\begin{remark}
	The same proof gives the following result. Let $P$ be a path and
	let $S\subseteq V(P)$ have size $m\ge1$. For each vertex of $S$,
	choose an incident chord of $P$. Then the graph formed by $P$ and
	the chosen chords contains paths of at least $1+cm$ distinct
	lengths between the ends of $P$.
\end{remark}

\section{Few cycle lengths relative to the circumference}
\label{sec:circumference}

For a tree $T$, let
\[
D(T)=\{d_T(u,v):u,v\text{ are distinct leaves of }T\}.
\]
Here $T[u,v]$ denotes the unique $(u,v)$-path in $T$,
$d_T(u,v)=\ell(T[u,v])$, and $\operatorname{diam}(T)$ is the
largest distance between two vertices of $T$.
The following result is due to Di Braccio, Katsamaktsis, Ma,
Malekshahian and Zhao~\cite{DB}.

\begin{lemma}[{Di Braccio et al.~\cite{DB}}]
	\label{lem:short-leaf-distances}
	There are absolute constants $C_1>0$ and $\alpha\in(0,1)$ such
	that for every integer $N\ge1$ and every even integer $n\ge N$,
	there is a tree $T$ of order $n$ in which every vertex has
	degree one or three and
	\[
	|D(T)\cap\{1,\ldots,N\}|\le C_1N^\alpha.
	\]
\end{lemma}

The following consequence of Lemma~\ref{lem:short-leaf-distances}
gives a tree with few distinct leaf-to-leaf distances and a
diameter between $k$ and $2k-1$.

\begin{lemma}\label{lem:sparse-trees}
	There are constants $C_0>0$ and $\alpha\in(0,1)$ such that for
	every integer $k\ge2$, there is a tree $T_k$ in which every
	vertex has degree one or three and
	\[
	k\le\operatorname{diam}(T_k)\le2k-1,\qquad
	|D(T_k)|\le C_0k^\alpha.
	\]
\end{lemma}

\begin{proof}
	Choose an even integer $n$ with $n\ge2k$ and $n>2^k$. Apply
	Lemma~\ref{lem:short-leaf-distances} with $N=2k$ to obtain
	a tree $T$ of order $n$ with
	$|D(T)\cap\{1,\ldots,2k\}|\le C_1(2k)^\alpha$.
	Root $T$ at a leaf, say $r$. A tree of maximum degree three rooted at $r$ and of height at most $k$ has at most
	$1+\sum_{i=1}^k2^{i-1}=2^k$ vertices. Thus $T$ has height
	greater than $k$.
	
	Choose a vertex $v$ of maximum depth such that $v$ lies on a
	path from $r$ to a leaf $u$ with $d_T(v,u)\ge k$.
	Let $S$ be the subtree induced by the vertices whose paths to
	$r$ contain $v$, and root $S$ at $v$. Then $v$ has two
	children and $S$ has height exactly $k$. Every leaf of $S$ is
	a leaf of $T$, and any two leaves of $S$ are at distance at
	most $2k$. Hence $|D(S)|\le C_1(2k)^\alpha$.
	
	Delete $v$ from $S$ and join its two children to obtain $T_k$.
	The degrees in $T_k$ are one and three, and its leaves are
	exactly those of $S$. For two leaves below the same child of $v$, their path lies
	entirely in that child's subtree, so their distance stays
	the same. For two leaves below different children, replacing
	the two edges through $v$ by a single edge decreases their
	distance by one. Thus $|D(T_k)|\le 2|D(S)|\le 2C_1(2k)^\alpha$.
	
	A leaf at depth $k$ in $S$ and a leaf below the other child of
	$v$ are at distance at least $k$ in $T_k$. Distances between
	leaves below the same child are at most $2k-2$, and distances
	between leaves below different children are at most $2k-1$.
	This proves the diameter bounds and completes the proof with
	$C_0=2^{1+\alpha}C_1$.
\end{proof}

\begin{proof}[\normalfont\bfseries Proof of Theorem~\ref{thm:circumference}]
Fix $k\ge2$, and take disjoint copies $T_k^+,T_k^-$ of the tree
in Lemma~\ref{lem:sparse-trees}.
For each leaf $v$ of $T_k$, let $v^+,v^-$ be its two copies.
Add two adjacent vertices $a_v,b_v$, each joined to both $v^+$
and $v^-$.
Let $H_v$ be the graph on $\{v^+,v^-,a_v,b_v\}$ consisting of
these five edges, so $H_v=K_4-v^+v^-$.
Denote the resulting graph by $G_k$.
Every vertex of $G_k$ has degree three.
Figure~\ref{fig:diamond} illustrates the construction for
$T_2=K_{1,3}$.

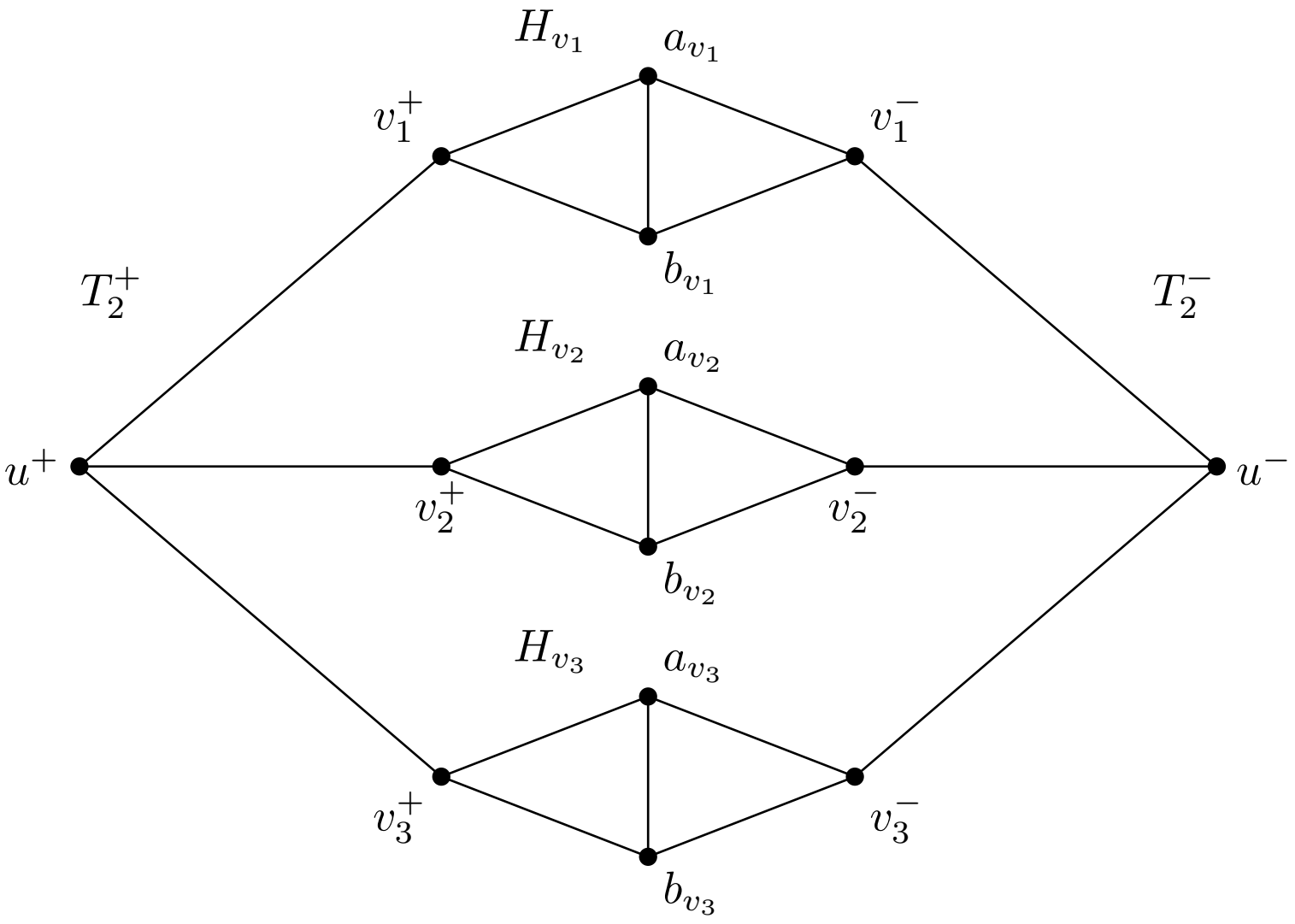
\begin{figure}[htbp]
\centering
\begin{tikzpicture}[x=1cm,y=1cm,line width=.5pt,
  line cap=round,line join=round,every node/.style={font=\small}]
\coordinate (up) at (-4.4,0);
\coordinate (um) at (4.4,0);
\foreach \i/\h in {1/2.4,2/0,3/-2.4}{
  \coordinate (vp\i) at (-1.6,\h);
  \coordinate (vm\i) at (1.6,\h);
  \coordinate (a\i) at (0,{\h+.62});
  \coordinate (b\i) at (0,{\h-.62});
  \draw (up)--(vp\i) (um)--(vm\i);
  \draw (vp\i)--(a\i)--(vm\i)--(b\i)--cycle (a\i)--(b\i);
}
\foreach \v in {up,um,vp1,vp2,vp3,vm1,vm2,vm3,a1,a2,a3,b1,b2,b3}{
  \fill (\v) circle (2pt);
}
\node[left,inner sep=4pt] at (up) {$u^+$};
\node[right,inner sep=4pt] at (um) {$u^-$};
\node at (-4.15,1.35) {$T_2^+$};
\node at (4.15,1.35) {$T_2^-$};
\foreach \i/\h in {1/2.4,2/0,3/-2.4}{
  \node[above right,inner sep=3pt] at (a\i) {$a_{v_\i}$};
  \node[below right,inner sep=3pt] at (b\i) {$b_{v_\i}$};
  \node at (-.75,{\h+.97}) {$H_{v_\i}$};
}
\node[above left,inner sep=3pt] at (vp1) {$v_1^+$};
\node[above right,inner sep=3pt] at (vm1) {$v_1^-$};
\node[below,inner sep=3pt] at (vp2) {$v_2^+$};
\node[below,inner sep=3pt] at (vm2) {$v_2^-$};
\node[below left,inner sep=3pt] at (vp3) {$v_3^+$};
\node[below right,inner sep=3pt] at (vm3) {$v_3^-$};
\end{tikzpicture}
\caption{The construction for $T_2=K_{1,3}$.}
\label{fig:diamond}
\end{figure}

We first verify $2$-connectivity.
Let $x\in V(G_k)$. By symmetry, we may assume that
$x\in V(T_k^+)$ or $x=a_v$ for some leaf $v$ of $T_k$.
If $x\in V(T_k^+)$, each component of $T_k^+-x$ contains a
leaf $u^+$ of $T_k^+$. The path $u^+a_u u^-$ joins that
component to $T_k^-$. Since every added vertex has a neighbour
in $T_k^-$, the graph $G_k-x$ is connected.
If $x=a_v$, the path $v^+b_v v^-$ joins the two tree copies
in $G_k-x$. Every remaining added vertex has a neighbour in
a tree copy, so $G_k-x$ is connected.
Therefore $G_k$ is $2$-connected.

For an edge $e$ of $T_k$, its two copies $e^+,e^-$ form a cut
of size two in $G_k$.
Every cycle uses both copies or neither.
Let $C$ be a cycle not contained in one graph $H_v$, and let
$J$ be the subgraph of $T_k$ consisting of the edges whose
copies belong to $C$.
Since $C$ is not contained in one graph $H_v$, the graph $J$
is nonempty.
If $J$ were disconnected, take a path in $T_k$ joining two
components of $J$. This path contains an edge $e\notin E(J)$,
so deleting $e$ separates the two components. Each component
contains an edge whose copies lie on $C$. Hence $C$ has
vertices on both sides of the cut $\{e^+,e^-\}$. Since
$e\notin E(J)$, the cycle $C$ uses neither cut edge, a
contradiction. Thus $J$ is connected.

At a non-leaf vertex of $T_k$ in $J$, the cycle uses exactly
two tree edges in each copy, so that vertex has degree two in $J$.
Hence $J$ is a path between two distinct leaves $u,v$ of $T_k$.
The cycle $C$ consists of the two copies of $T_k[u,v]$, a path
between the two copies of $u$ in $H_u$, and a similar path in $H_v$.
Each of the latter paths has length two or three.
Since cycles contained in $H_v$ have length three or four,
\[
\mathcal L(G_k)
\subseteq
\{3,4\}\cup
\bigcup_{d\in D(T_k)}\{2d+4,2d+5,2d+6\}.
\]
Therefore
\[
|\mathcal L(G_k)|\le2+3|D(T_k)|\le2+3C_0k^\alpha.
\]
Taking $u,v$ at distance $\operatorname{diam}(T_k)$ and using
a path of length two in each of $H_u,H_v$ gives
$c(G_k)\ge2\operatorname{diam}(T_k)+4\ge2k+4$.
It follows that
\[
c(G_k)\longrightarrow\infty,\enspace
\frac{|\mathcal L(G_k)|}{c(G_k)}
\le\frac{2+3C_0k^\alpha}{2k+4}\longrightarrow0.
\]
\end{proof}

\section{The Bondy--Jackson conjecture}\label{sec:bondy-jackson}

Thomason~\cite{Thomason1978} proved that if $a$ and $b$ are
distinct vertices of a graph of order at least three and every vertex other
than $a$ and $b$ has odd degree, then the number of Hamilton
$(a,b)$-paths is even. Even for planar graphs, this conclusion
can fail if the odd degree condition is replaced by the condition that
every vertex other than $a$ and $b$ has degree at least three. To see this, let
$W$ be the wheel with four vertices
on the rim and let $ab$ be a rim edge. Each Hamilton cycle
of $W$ is obtained from the rim by replacing one edge by a path of length
two through the centre. Exactly three of these cycles contain $ab$.
Thus $W-ab$ has exactly three Hamilton $(a,b)$-paths.

Suppose now that $G$ is a planar graph of order at least three and $P_0$
is a Hamilton $(a,b)$-path in $G$ whose internal vertices all have degree at least three.
To find a second such path, it suffices to find a family of Hamilton
$(a,b)$-paths of even cardinality containing $P_0$. We describe how
to obtain such a family by modifying Thomason's lollipop method.

Consider all Hamilton paths in $G$ with initial vertex $a$.
Let $P=v_1v_2\cdots v_n$ be such a path, where $v_1=a$ and $v_n=z$. Suppose
that $z$ is adjacent to $v_i$ for some $1\le i\le n-2$.
Let $x=v_i$ and $y=v_{i+1}$. Replacing $xy$ by $xz$ gives the Hamilton path
\[
 Q=v_1\cdots v_i v_n v_{n-1}\cdots v_{i+1}.
\]
We call this operation a \emph{lollipop switch} at $x$. We allow $i=1$,
in which case the initial edge changes. The same operation at $x$ on
$Q$, using $xy$, gives back $P$.

Let $L_a$ be the graph whose vertices are the Hamilton paths of $G$
with initial vertex $a$, two paths being adjacent if one is obtained
from the other by a lollipop switch. Different edges $xz$ give different
neighbours of $P$ since $xz$ is the only edge of $Q$ outside $P$. Thus
$\deg_{L_a}(P)=\deg_G(z)-1$. We wish to find an induced subgraph of $L_a$
containing $P_0$ in which a path has degree one if its final
vertex is $b$, and degree two otherwise. The handshaking lemma then gives
the desired parity.

We now assume that $G$ is a $2$-connected plane graph. We justify
this assumption in the proof of Theorem~\ref{thm:path} below.
We use the faces of $G$ to determine which paths to choose. For a vertex
$v$ and an edge $e$ of $G$, let $\F(v)$ and $\F(e)$ denote the sets of
faces incident with $v$ and $e$, respectively. Since the boundary of
each face is a cycle, $|\F(v)|=\deg_G(v)$ and $|\F(e)|=2$. For an edge $au$,
let $R(au)$ be the face immediately clockwise from $au$ at $a$, where
$au$ is directed from $a$ to $u$.

Let $P$ be a Hamilton path with initial vertex $a$ and initial edge
$aw$. We assign to each edge outside $P$ one of its two incident faces
so that distinct edges receive distinct faces. Let $G^*$ be the dual of $G$, in which
parallel edges are allowed, and let $e^*$ denote the edge dual to $e$.
Let $T_P$ be the spanning subgraph of $G^*$ with edge set
\[
 \{e^*:e\in E(G)\setminus E(P)\}.
\]
If $e=uv$ is outside $P$, then $e^*$ is the only
edge of $T_P$ joining a face inside the cycle $P[u,v]+e$ to a face
outside it. Indeed, only the edges of this cycle have incident faces on
opposite sides, and $e$ is its only edge outside $P$. Thus every edge
of $T_P$ is a cut edge. By Euler's formula,
\[
 |E(T_P)|=|E(G)|-|V(G)|+1=|V(T_P)|-1.
\]
It follows that $T_P$ is a tree.

Direct the edges of $T_P$ away from the root $R(aw)$. For each edge $e$
outside $P$, let $\lambda_P(e)$ be the face at the head of $e^*$.
We call $\lambda_P(e)$ the \emph{label} of $e$.
The labels are distinct since every face other than the root has
indegree one in $T_P$ and the root has indegree zero.

The next lemma shows how to determine the label of an edge from the
cyclic order of the edges at one of its end vertices.

\begin{lemma}\label{lem:local}
Let $uv$ be an edge outside $P$ such that $u$ precedes $v$ on $P$.
\begin{enumerate}[label=\textup{(\roman*)},leftmargin=*,nosep]
\item If $u=a$, then $\lambda_P(uv)=R(av)$.
\item If $u\ne a$, let $t$ and $s$ be the predecessor and the successor
of $u$ on $P$, respectively. Then $\lambda_P(uv)$ is the face immediately
next to $uv$ in the sector at $u$ bounded by $uv$ and $us$ that does
not contain $ut$.
\end{enumerate}
\end{lemma}

\begin{proof}
Let $C=P[u,v]+uv$. As $(uv)^*$ is the only edge of $T_P$ joining the
two sides of $C$, it is directed from the side containing the root
$R(aw)$ to the other side. Thus $\lambda_P(uv)$ is the face incident
with $uv$ on the latter side.

If $u=a$, then $aw$ and $av$ are the two edges of $C$ incident with
$a$. The faces immediately clockwise from these two edges at $a$ lie
in different sectors and hence on opposite sides of $C$. This proves
\textup{(i)}.

Suppose that $u\ne a$. Since $P[a,u]$ meets $C$ only at $u$, the edge
$ut$ approaches $u$ from the side of $C$ containing $a$. The root is
on this side as it is incident with $a$. Thus the sector between $uv$
and $us$ avoiding $ut$ lies on the other side of $C$, proving
\textup{(ii)}.
\end{proof}

For each $v\in V(G)\setminus\{a\}$, let
\[
 D_P(v)=\F(v)\setminus
 \{\lambda_P(e):e\in E(G)\setminus E(P),\ e\text{ is incident with }v\}.
\]
Since the $\deg_G(v)-\deg_P(v)$ edges outside $P$ incident with $v$ have
distinct labels in $\F(v)$, we have
\begin{equation}\label{eq:size}
 |D_P(v)|=\deg_P(v).
\end{equation}
In particular, $D_P(v)$ consists of two faces if $v$ is an internal
vertex of $P$ and one face if $v$ is the final vertex of $P$.

For each $v\ne a$, let $B_v$ be a fixed set of two or three faces in
$\F(v)$. We require that
\begin{equation}\label{eq:cover}
 \F(uv)\subseteq B_u\ \text{ or }\ \F(uv)\subseteq B_v
 \qquad\text{for every }uv\in E(G-a).
\end{equation}
We call a Hamilton path $P$ with initial vertex $a$ \emph{admissible}
if $D_P(v)\subseteq B_v$ for every $v\ne a$. Let $H$ be the subgraph of
$L_a$ induced by the admissible paths. The following lemma explains the choice of
the sizes of the sets $B_v$ and the role of \eqref{eq:cover}.

\begin{lemma}\label{lem:degree}
Suppose that \eqref{eq:cover} holds. If $P$ is an admissible path with
final vertex $z$, then
\[
 \deg_H(P)=|B_z|-1.
\]
Consequently, the number of admissible paths whose final vertex $z$
satisfies $|B_z|=2$ is even.
\end{lemma}

\begin{proof}
Let $xz$ be an edge outside $P$ incident with $z$, let $y$ be the
successor of $x$ on $P$, and let $Q=P-xy+xz$.

\begin{claim}\label{c1}
$Q$ is admissible if and only if $\lambda_P(xz)\in B_z$.
\end{claim}

\begin{proof}
We first determine which edges outside both $P$ and $Q$ change
labels. Let $uv\in E(G)\setminus(E(P)\cup E(Q))$ with $u$ preceding
$v$ on $P$. Suppose first that $u$ precedes $x$ on $P$. Then $u$ still
precedes $v$ on $Q$. If $u=a$, Lemma~\ref{lem:local}\textup{(i)}
gives $\lambda_P(uv)=\lambda_Q(uv)$. If $u\ne a$, the predecessor
and successor of $u$ are the same on $P$ and $Q$, so
$\lambda_P(uv)=\lambda_Q(uv)$ by Lemma~\ref{lem:local}\textup{(ii)}.
If $u$ follows $x$ on $P$, the switch reverses $P[u,v]$, so
$P[u,v]+uv$ and $Q[u,v]+uv$ are the same cycle. For both paths,
the label of $uv$ is the face incident with $uv$ on the side of
this cycle that does not contain $a$. Thus only an edge $uv$
with $u=x$ can change labels. If $x=a$, even these labels remain
unchanged by Lemma~\ref{lem:local}\textup{(i)}.

Suppose that $x\ne a$. Let $t$ be the predecessor of $x$ on $P$.
In the sector between $xy$ and $xz$ that does not contain $xt$,
let the edges incident with $x$ be
$xy,xu_1,\ldots,xu_k,xz$ in this order, and let $F_0,F_1,\ldots,F_k$
be the faces between consecutive edges in this order (see
Figure~\ref{fig:switch}). These faces are distinct since the boundary
of each face is a cycle.
Each $u_i$ lies strictly between $y$ and $z$ on $P$.
Indeed, $P[a,x]$ meets the cycle $C=P[x,z]+xz$ only at $x$.
All vertices of $P[a,x]$ other than $x$ lie on the side of $C$
containing $xt$ near $x$, whereas each $xu_i$ leaves $x$ on the
other side. If $u_i$ preceded $x$ on $P$, the edge $xu_i$ would
have to cross $C$, which is impossible. Since $G$ is simple,
the $u_i$ are distinct and none of them is $y$ or $z$.
By Lemma~\ref{lem:local}\textup{(ii)}, $\lambda_P(xz)=F_k$ and
$\lambda_Q(xy)=F_0$, while $\lambda_P(xu_i)=F_{i-1}$ and
$\lambda_Q(xu_i)=F_i$ for $1\le i\le k$.
For any $xv\in E(G)\setminus(E(P)\cup E(Q))$ with $x$ preceding $v$
on $P$ and $v\notin\{y,u_1,\ldots,u_k,z\}$, the edge $xv$ lies
outside the sector bounded by $xy$ and $xz$ that avoids $xt$.
Thus $xy$ and $xz$ lie in the same one of the two sectors bounded
by $xt$ and $xv$. By Lemma~\ref{lem:local}\textup{(ii)},
$\lambda_P(xv)=\lambda_Q(xv)$.
The labels of $xz,xu_1,\ldots,xu_k$ on $P$ form the same set
$\{F_0,\ldots,F_k\}$ as the labels of $xy,xu_1,\ldots,xu_k$ on $Q$,
and all other labels at $x$ remain unchanged. Consequently, for
$k\ge 0$,
\begin{equation}\label{eq:x}
 D_Q(x)=D_P(x)\quad\text{and}\quad
 D_P(x)\cap\{F_0,\ldots,F_k\}=\emptyset.
\end{equation}
Thus, when $x\ne a$, the only edges outside both $P$ and $Q$
whose labels change are $xu_1,\ldots,xu_k$.

\begin{figure}[htbp]
\centering
\begin{tikzpicture}[x=1.12cm,y=1.08cm,>=Stealth,
    used/.style={line width=1.05pt,line cap=round},
    other/.style={line width=.65pt,dash pattern=on 3pt off 1.7pt},
    dual/.style={line width=.72pt,-{Stealth[length=2mm,width=1.6mm]}},
    every node/.style={font=\small,inner sep=2.7pt}]
\foreach \offset/\state in {0/0,7.0/1}{
  \begin{scope}[shift={(\offset,0)}]
    \coordinate (t) at (0,-.64);
    \coordinate (x) at (0,0);
    \coordinate (y) at (-2.28,1.58);
    \coordinate (z) at (2.28,1.58);
    \coordinate (p) at (-.95,2.58);
    \coordinate (q) at (.95,2.58);
    \coordinate (f0) at (-1.19,1.35);
    \coordinate (f1) at (0,1.70);
    \coordinate (f2) at (1.19,1.35);
    \fill[black!5] (x)--(y)--(p)--(q)--(z)--cycle;
    \draw[used] (t)--(x) (y)--(p)--(q)--(z);
    \draw[other] (p)--(x)--(q);
    \ifnum\state=0
      \draw[used] (y)--(x);
      \draw[other] (z)--(x);
      \draw[dual] (1.90,.64)--(f2);
      \draw[dual] (f2)--(f1);
      \draw[dual] (f1)--(f0);
      \node[below] at (0,-.90) {$P$};
    \else
      \draw[used] (z)--(x);
      \draw[other] (y)--(x);
      \draw[dual] (-1.90,.64)--(f0);
      \draw[dual] (f0)--(f1);
      \draw[dual] (f1)--(f2);
      \node[below] at (0,-.90) {$Q$};
    \fi
    \foreach \i in {0,1,2}{
       \fill (f\i) circle (1pt);
       \node[above=2pt] at (f\i) {$F_{\i}$};
    }
    \foreach \v in {t,x,y,z,p,q} \fill (\v) circle (1.6pt);
    \node[right=1pt] at (t) {$t$};
    \node[left] at (y) {$y$};
    \node[right] at (z) {$z$};
    \node[below left] at (x) {$x$};
    \node[above] at (p) {$u_1$};
    \node[above] at (q) {$u_2$};
  \end{scope}
}
\node at (3.50,1.40) {$\longleftrightarrow$};
\end{tikzpicture}
\caption{A lollipop switch at $x$ for $k=2$. Solid edges are path edges.
Each arrow points to the face labelling the edge it crosses.}
\label{fig:switch}
\end{figure}
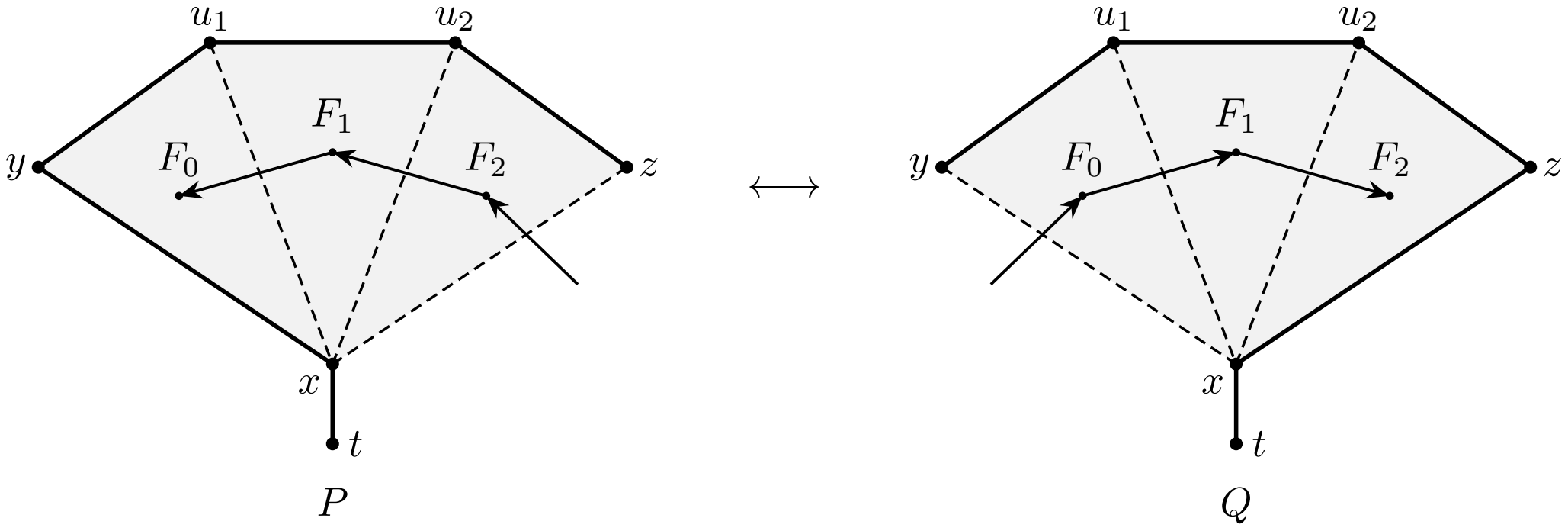

In both cases, every edge outside both paths that is incident with
$y$ or $z$ keeps its label. In passing from $P$ to $Q$, the set of
incident edges outside the path loses $xz$ at $z$ and gains $xy$
at $y$. Since the labels are distinct, we have
\begin{equation}\label{eq:end-update}
 D_Q(z)=D_P(z)\cup\{\lambda_P(xz)\},\qquad
 D_Q(y)=D_P(y)\setminus\{\lambda_Q(xy)\}.
\end{equation}
Here $\lambda_P(xz)\notin D_P(z)$ and $\lambda_Q(xy)\in D_P(y)$.
In particular, if $Q$ is admissible, then
$\lambda_P(xz)\in D_Q(z)\subseteq B_z$.

Conversely, suppose that $\lambda_P(xz)\in B_z$.
Since $P$ is admissible, \eqref{eq:end-update} gives
\[
 D_Q(z)\subseteq B_z\quad\text{and}\quad
 D_Q(y)\subseteq D_P(y)\subseteq B_y.
\]
If $x=a$, then $D_Q(v)=D_P(v)\subseteq B_v$ for every
$v\notin\{a,y,z\}$, so $Q$ is admissible.

Suppose that $x\ne a$. Since only $xu_1,\ldots,xu_k$ change labels,
we have $D_Q(v)=D_P(v)\subseteq B_v$ for every
$v\in V(G)\setminus\{a,x,y,z,u_1,\ldots,u_k\}$.
By \eqref{eq:x}, $D_Q(x)=D_P(x)\subseteq B_x$.
It remains to consider $u_1,\ldots,u_k$.
For $1\le i\le k$, we have
$\F(xu_i)=\{F_{i-1},F_i\}$, and so $D_P(x)\cap \F(xu_i)=\emptyset$ by \eqref{eq:x}.
Since $x$ is an internal vertex of $P$, we have $|D_P(x)|=2$.
As $D_P(x)\subseteq B_x$ and $|B_x|\le 3$, at most one of $F_{i-1}$ and $F_i$ can belong to $B_x$.
Thus $\F(xu_i)\nsubseteq B_x$.
Since $xu_i\in E(G-a)$, \eqref{eq:cover} implies $\F(xu_i)\subseteq B_{u_i}$.
At $u_i$, only the label of $xu_i$ changes, from $F_{i-1}$ to
$F_i$. Thus
\[
 D_Q(u_i)=(D_P(u_i)\setminus\{F_i\})\cup\{F_{i-1}\}
 \subseteq D_P(u_i)\cup\{F_{i-1}\}\subseteq B_{u_i}.
\]
Hence $Q$ is admissible, proving the claim.
\end{proof}

Each edge outside $P$ incident with $z$ gives a distinct neighbour
of $P$ in $L_a$. By Claim~\ref{c1}, this neighbour belongs to $H$
if and only if the label of the edge belongs to $B_z$. Thus the
neighbours of $P$ in $H$ are in one-to-one correspondence with
the faces in $B_z\setminus D_P(z)$.
As $D_P(z)\subseteq B_z$ and $|D_P(z)|=1$, we have $\deg_H(P)=|B_z|-1$.
Since each $B_z$ has size two or three, the paths in $H$ whose
final vertex $z$ satisfies $|B_z|=2$ are precisely the vertices of
odd degree in $H$. By the handshaking lemma, their number is even.
\end{proof}

\begin{proof}[\normalfont\bfseries Proof of Theorem~\ref{thm:path}]
Suppose to the contrary that the theorem is false. Choose a
counterexample $G$ with as few edges as possible, and let
$P$ be the unique Hamilton $(a,b)$-path in $G$. Every internal
vertex of $P$ has degree at least three in $G$. In particular,
$|V(G)|\ge 4$.

We first show that $G$ is $2$-connected. Suppose that $c$ is a cut
vertex of $G$. Clearly, $c\notin\{a,b\}$ since deleting either end
vertex of $P$ leaves a spanning path in the resulting graph.
As $P-c$ consists of two paths covering $G-c$, there are exactly
two components of $G-c$, one containing $a$ and the other containing
$b$. By symmetry, we may assume that the component $K$ containing
$a$ has at least two vertices. Let $G'=G[V(K)\cup\{c\}]$.
Then $P[a,c]$ is the unique Hamilton $(a,c)$-path in $G'$, as a
second such path together with $P[c,b]$ would give a second
Hamilton $(a,b)$-path in $G$. Moreover, every internal vertex of
$P[a,c]$ has all its neighbours in $G'$ and hence has degree at least
three in $G'$. Thus $G'$ is a counterexample with fewer edges than $G$,
a contradiction.

Next, every edge outside $P$ is incident with an internal vertex
of $P$ of degree three in $G$. Otherwise, deleting an edge for which this
fails leaves all internal vertices of $P$ of degree at least three and
preserves the uniqueness of $P$, contrary to the choice of $G$.

Fix a plane embedding of $G$. We shall choose the sets $B_v$ so
that $P$ is admissible, \eqref{eq:cover} holds and $b$ is the only
vertex for which $|B_v|=2$.
Write $P=v_1v_2\cdots v_n$, where $v_1=a$ and $v_n=b$.
By \eqref{eq:size}, $|D_P(v_i)|=2$ for $2\le i\le n-1$ and $|D_P(b)|=1$.

\begin{claim}\label{cunion}
For $2\le i\le n-1$, $\F(v_iv_{i+1})\subseteq D_P(v_i)\cup D_P(v_{i+1})$.
\end{claim}

\begin{proof}
If a face $F\in\F(v_iv_{i+1})$ belongs to neither $D_P(v_i)$ nor
$D_P(v_{i+1})$, then $F$ labels an edge outside $P$ at each of
$v_i$ and $v_{i+1}$. Since the labels are distinct, these two edges
coincide. Thus the edge is $v_iv_{i+1}$, contrary to $v_iv_{i+1}\in E(P)$.
\end{proof}

For $2\le i\le n-1$, choose a set $B_{v_i}$ of three faces in
$\F(v_i)$ containing $D_P(v_i)$. If $\F(v_iv_{i+1})$ meets
$D_P(v_i)$, choose $B_{v_i}$ to contain $\F(v_iv_{i+1})$ as well.
This is possible since $|\F(v_i)|=\deg_G(v_i)\ge3$ and in this
case $|D_P(v_i)\cup\F(v_iv_{i+1})|\le3$. Choose a set $B_b$ of
two faces in $\F(b)$ containing $D_P(b)$, which is possible since
$G$ is $2$-connected.

Clearly, $P$ is admissible. We verify \eqref{eq:cover} first for
the edges $v_iv_{i+1}$ with $2\le i\le n-1$.
If $\F(v_iv_{i+1})$ meets $D_P(v_i)$, then
$\F(v_iv_{i+1})\subseteq B_{v_i}$ by construction. Otherwise,
Claim~\ref{cunion} gives
$\F(v_iv_{i+1})\subseteq D_P(v_{i+1})\subseteq B_{v_{i+1}}$.
Finally, every edge $e\in E(G-a)\setminus E(P)$ is incident with
an internal vertex $v_i$ of degree three in $G$. Thus
$B_{v_i}=\F(v_i)$, so $\F(e)\subseteq B_{v_i}$.
This proves \eqref{eq:cover}.

Since $b$ is the only vertex $v\ne a$ with $|B_v|=2$, Lemma~\ref{lem:degree}
implies that the number of admissible Hamilton $(a,b)$-paths is even.
One of them is $P$, so there is another one, a contradiction.
\end{proof}

Theorem~\ref{thm:path} applies even when no plane embedding of $G$ has
a face incident with both $a$ and $b$. For example, let $G$ be obtained from $K_5-ab$
by subdividing each edge of a Hamilton $(a,b)$-path once. Each new
vertex has degree two, so both edges incident with it must be in every
Hamilton $(a,b)$-path. Thus $G$ has a unique Hamilton $(a,b)$-path.
If $a$ and $b$ were incident with a common face, then $G+ab$ would be
planar. However, $G+ab$ is a subdivision of $K_5$.

The following corollary strengthens a result of Bondy and
Jackson~\cite{BJ}.

\begin{corollary}\label{cor:edge}
Let $ab$ be an edge of a graph $G$ such that $G-ab$ is planar. If $ab$
is contained in exactly one Hamilton cycle of $G$, then some vertex
in $V(G)\setminus\{a,b\}$ has degree two in $G$.
\end{corollary}

\begin{proof}
The Hamilton cycles of $G$ containing $ab$ correspond bijectively
to the Hamilton $(a,b)$-paths in $G-ab$. Thus $G-ab$ has a unique
Hamilton $(a,b)$-path. By Theorem~\ref{thm:path}, some vertex other
than $a$ and $b$ has degree two in $G-ab$ and hence in $G$.
\end{proof}

We now obtain a slightly stronger form of Conjecture~\ref{conj:BJ}.

\begin{corollary}\label{cor:BJ}
Every uniquely Hamiltonian planar graph has at least two vertices of
degree two. If its order is at least four, then two such vertices can be chosen
to be nonadjacent.
\end{corollary}

\begin{proof}
Let $G$ be a uniquely Hamiltonian planar graph with Hamilton cycle
$C$, and let $S$ be the set of vertices of degree two in $G$. By
Corollary~\ref{cor:edge}, for every edge
$ab$ of $C$, there is a vertex in $S\setminus\{a,b\}$. In particular,
$|S|\ge 2$. Suppose that $G$ has order at least four. If $|S|=2$, the two
vertices of $S$ are nonconsecutive on $C$ by the preceding observation.
If $|S|\ge 3$, some two vertices of $S$ are nonconsecutive on $C$ since
$C$ has length at least four. In either case these two vertices are
nonadjacent in $G$ as both have degree two.
\end{proof}

The bound in Corollary~\ref{cor:BJ} is sharp for every order $n\ge 4$.
Let $G$ be obtained from a path $P$ of order $n-1$ by adding a vertex
$v$ adjacent to every vertex of $P$. Clearly, $G$ is planar and the two
end vertices of $P$ are the only vertices of degree two in $G$. The path
$P$ together with the two edges joining its end vertices to $v$ forms
a Hamilton cycle. This cycle is unique since deleting $v$ from any
Hamilton cycle leaves $P$.

For completeness, we give a direct proof of~\ref{it:three-cycles}
in the introduction.

\begin{corollary}\label{cor:three}
Every Hamiltonian planar graph $G$ with $\delta(G)\ge3$ has at least
three Hamilton cycles.
\end{corollary}

\begin{proof}
Let $C$ be a Hamilton cycle of $G$. By Corollary~\ref{cor:edge}, every
edge of $C$ is contained in a Hamilton cycle different from $C$. Let
$C'$ be one such cycle and let $e\in E(C)\setminus E(C')$. A Hamilton
cycle different from $C$ containing $e$ is also different from $C'$.
Thus $G$ has at least three Hamilton cycles.
\end{proof}

The bound in Corollary~\ref{cor:three} is sharp as $K_4$ has exactly
three Hamilton cycles.

\section*{Declaration of AI Use}

The authors obtained the proofs with the assistance of ChatGPT
(GPT-6.2 Astra). For the proof of Theorem~\ref{thm:lengths},
the authors developed the proof strategy and introduced
the idea of using partially ordered sets.
The authors directed the research process and independently
verified all mathematical arguments.
The authors take full responsibility for the content of this paper.


\begin{thebibliography}{99}

\bibitem{Bondy1971}
J. A. Bondy,
Pancyclic graphs I,
J. Combin. Theory Ser. B 11 (1971), 80--84.

\bibitem{Bondy1975}
J. A. Bondy,
Pancyclic graphs: recent results,
in \emph{Infinite and Finite Sets}, Vol.~I
(A. Hajnal, R. Rado and V. T. S\'os, eds.),
Colloq. Math. Soc. J\'anos Bolyai 10,
North-Holland, Amsterdam, 1975, 181--187.

\bibitem{BJ}
J. A. Bondy and B. Jackson,
Vertices of small degree in uniquely Hamiltonian graphs,
J. Combin. Theory Ser. B 74 (1998), 265--275.

\bibitem{BGS}
M. Buci\'c, L. Gishboliner and B. Sudakov,
Cycles of many lengths in Hamiltonian graphs,
Forum Math. Sigma 10 (2022), e70, 1--20.

\bibitem{DB}
F. Di Braccio, K. Katsamaktsis, J. Ma, A. Malekshahian and Z. Zhao,
Leaf-to-leaf paths and cycles in degree-critical graphs,
Combinatorica 46 (2026), Article~11.

\bibitem{Dilworth}
R. P. Dilworth,
A decomposition theorem for partially ordered sets,
Ann. of Math. (2) 51 (1950), 161--166.

\bibitem{DCS}
N. Dragani\'c, D. Munh\'a Correia and B. Sudakov,
Pancyclicity of Hamiltonian graphs,
J. Eur. Math. Soc. 28 (2026), 4047--4062.

\bibitem{EntringerSwart}
R. C. Entringer and H. Swart,
Spanning cycles of nearly cubic graphs,
J. Combin. Theory Ser. B 29 (1980), 303--309.

\bibitem{Fleischner}
H. Fleischner,
Uniquely Hamiltonian graphs of minimum degree 4,
J. Graph Theory 75 (2014), 167--177.

\bibitem{GaoHuoLiuMa2022}
J. Gao, Q. Huo, C.-H. Liu and J. Ma,
A unified proof of conjectures on cycle lengths in graphs,
Int. Math. Res. Not. IMRN (2022), no.~10, 7615--7653.

\bibitem{GKN}
A. Gir\~ao, T. Kittipassorn and B. Narayanan,
Long cycles in Hamiltonian graphs,
Israel J. Math. 229 (2019), 269--285.

\bibitem{GMZ}
J. Goedgebeur, B. Meersman and C. T. Zamfirescu,
Graphs with few hamiltonian cycles,
Math. Comp. 89 (2020), 965--991.

\bibitem{HakimiSchmeichelThomassen1979}
S. L. Hakimi, E. F. Schmeichel and C. Thomassen,
On the number of Hamiltonian cycles in a maximal planar graph,
J. Graph Theory 3 (4) (1979), 365--370.

\bibitem{Hamidoune2008}
Y. O. Hamidoune,
Some additive applications of the isoperimetric approach,
Ann. Inst. Fourier (Grenoble) 58 (2008), 2007--2036.

\bibitem{KFR}
B. Klocker, H. Fleischner and G. R. Raidl,
A lower bound for the smallest uniquely hamiltonian planar graph with
minimum degree three,
Appl. Math. Comput. 380 (2020), 125233.

\bibitem{Letzter}
S. Letzter,
Pancyclicity of highly connected graphs,
J. Eur. Math. Soc. (2026), published online first,
\href{https://doi.org/10.4171/JEMS/1808}{doi:10.4171/JEMS/1808}.

\bibitem{LiLiu2026}
C. Li and F. Liu, On the minimum number of Hamilton cycles in
Hamiltonian threshold graphs: a simple proof,
Electron. J. Combin. 33 (4) (2026), P4.25.

\bibitem{LiYuZhou}
C. Li, G. Yu and B. Zhou, New lower bounds on the number of Hamiltonian
cycles in bipartite graphs, Discrete Math. 350 (4) (2027), 115570.

\bibitem{LiuWangYu2022}
X. Liu, Z. Wang and X. Yu, Counting Hamiltonian cycles in planar
triangulations, J. Combin. Theory Ser. B 155 (2022), 256--277.

\bibitem{LoQian2022}
O.-H. S. Lo and J. Qian, Hamiltonian cycles in 4-connected planar
and projective planar triangulations with few 4-separators,
SIAM J. Discrete Math. 36 (2) (2022), 1496--1501.

\bibitem{LoZamfirescu2025}
O.-H. S. Lo and C. T. Zamfirescu, Counting cycles in planar
triangulations, J. Combin. Theory Ser. B 170 (2025), 335--351.

\bibitem{Milans}
K. G. Milans, F. Pfender, D. Rautenbach, F. Regen and D. B. West,
Cycle spectra of Hamiltonian graphs,
J. Combin. Theory Ser. B 102 (2012), 869--874.

\bibitem{NPS}
L. Narins, A. Pokrovskiy and T. Szab\'o,
Graphs without proper subgraphs of minimum degree 3 and short cycles,
Combinatorica 37 (2017), 495--519.

\bibitem{Olson1984}
J. E. Olson,
On the sum of two sets in a group,
J. Number Theory 18 (1984), 110--120.

\bibitem{QiaoZhan2020}
P. Qiao and X. Zhan, The minimum number of Hamilton cycles in a
Hamiltonian threshold graph of a prescribed order,
J. Graph Theory 93 (2) (2020), 222--229.

\bibitem{Ruzsa}
I. Z. Ruzsa,
Sumsets and structure,
in \emph{Combinatorial Number Theory and Additive Group Theory},
Adv. Courses Math. CRM Barcelona,
Birkh\"auser, Basel, 2009, 87--210.

\bibitem{SudakovVerstraete2008}
B. Sudakov and J. Verstra\"ete,
Cycle lengths in sparse graphs,
Combinatorica 28 (2008), 357--372.

\bibitem{Thomassen1996}
C. Thomassen,
On the number of Hamiltonian cycles in bipartite graphs,
Combin. Probab. Comput. 5 (1996), 437--442.

\bibitem{Thomason1978}
A. G. Thomason,
Hamiltonian cycles and uniquely edge colourable graphs,
Ann. Discrete Math. 3 (1978), 259--268.

\bibitem{Tutte1946}
W. T. Tutte,
On Hamiltonian circuits,
J. London Math. Soc. 21 (1946), 98--101.

\bibitem{Verstraete}
J. Verstra\"ete,
\href{https://mathweb.ucsd.edu/~jverstra/PAPERS/cycles-survey-final-revision.pdf}
{Extremal problems for cycles in graphs},
in \emph{Recent Trends in Combinatorics},
IMA Vol. Math. Appl. 159,
Springer, Cham, 2016, 83--116.

\end{thebibliography}
\end{document}